\documentclass[reqno,12pt]{amsart}
\usepackage{amsmath}
\usepackage{amsfonts}
\usepackage{amssymb}
\usepackage{verbatim}
\usepackage[left=2.9cm,right=2.9cm,top=3cm,bottom=3cm]{geometry}

\usepackage[utf8]{inputenc}
\usepackage[T1]{fontenc}

\usepackage{enumerate}

\usepackage{color}
\usepackage{graphicx}

\usepackage{hyperref}

\newcommand{\mE}{{\mathbb E}}

\newcommand{\mP}{{\mathbb P}}

\newcommand{\mR}{{\mathbb R}}

\newcommand{\F}{\mathcal{F}}

\newcommand{\R}{\mathbb R}
\newcommand{\1}{\mathbf 1}

  \definecolor{dgreen}{rgb}{.64,.0,.64}

\newtheorem{theorem}{Theorem}
\newtheorem{lemma}{Lemma}
\newtheorem{prop}{Proposition}
\newtheorem{corollary}{Corollary}

\newtheorem{rem}{Remark}

\newtheorem{assumption}{Assumption}

\newtheorem{definition}{Definition}

\title[Estimating the interaction graph]{Estimating the interaction graph of a stochastic neuronal dynamics with excitatory and inhibitory mechanisms of different type}

\author[E.\,De Santis]{E.\,De Santis}
\address{Dipartimento di Matematica, Universit\`a di Roma La Sapienza,
Piazzale Aldo Moro, 5, 00185, Rome, Italy}
\email{emilio.desantis@uniroma1.it}

\author[A.\,Galves]{A.\,Galves$^{\dagger}$}
\address{Instituto de Matem\'atica e Estat\'{i}stica, Universidade de S\~ao Paulo, Rua do Mat\~ao 1010, 05508-090, S\~ao
Paulo, Brazil.}
\email{galves@usp.br}

\author[G.\,Nappo]{G.\,Nappo}
\address{Dipartimento di Matematica, Universit\`a di Roma La Sapienza, Piazzale Aldo Moro, 5, 00185, Rome, Italy}
\email{nappo@mat.uniroma1.it}

\author[M.\,Piccioni]{M.\,Piccioni}
\address{Dipartimento di Matematica, Universit\`a di Roma La Sapienza, Piazzale Aldo Moro, 5, 00185, Rome, Italy}
\email{mauropiccioni129@gmail.com}

\author[C.\,Pouzat]{C.\,Pouzat$^{\dagger}$}
\address{Institut de Recherche Mathématique Avancée (IRMA), 
CNRS UMR 7501, 7, rue René Descartes, 67084 Strasbourg Cedex, France}
\email{christophe.pouzat@math.unistra.fr}
\thanks{$^{\dagger}$Deceased.}
\thanks{Corresponding author: E.\,De Santis (\texttt{emilio.desantis@uniroma1.it}).}
\begin{document}

\begin{abstract} In this paper we address the question of identifying the synaptic connections in a finite neuronal network model in continuous time, from the observation of their spiking activity. The model was proposed by Hodara and Locherbach (2017),
following the pioneering one introduced in discrete time by Galves and Locherbach (2013).
It is a system of interacting point processes where a neuron, after sending a spike to its post-synaptic neighbors, resets to a reference value its membrane potential,which is responsible for its changes in intensity. Several different mechanisms are postulated for the effect of the spikes of a neuron on the membrane potential of a postsynaptic neighbor: in the excitatory case this influence is felt immediately, whereas in the inhibitory case it is smoothly delayed. Moreover, in both cases this effect generally decays with time. As in De~Santis et al.~ (2022)
the detection procedure employs suitably adapted correlation estimators, which, for each pair of possibly interacting neurons, require only the observation of the joint activity. As a consequence, the procedure is guaranteed to work even when the network is partially observed, as happens in real data sets. We provide sufficient conditions on the parameters of the network for the detection of a synaptic connection, obtained by means of explicit bounds on the probability of misclassification errors, as the window of observation of the network grows to infinity.


\end{abstract}

\maketitle
\section{Introduction} \label{intro}

\noindent
This paper is devoted to a particular class of multivariate point processes on the positive real line
\begin{equation}\label{defspikeproc}
N^{i}(A)=\sum_{n\ge 1}\1_{\{ T^{i}_n \in A\}}, \,\,\, i\in I,\,\,\, A \subset [0, +\infty)
\end{equation}
modeling the \textit{spike trains} of a finite set $I$ of neurons, which has been first proposed by Galves and Locherbach \cite{Galves-Loch:13} in discrete time, and later extended to the continuous time framework by Hodara and Locherbach \cite{Hodara-Locherbach-2017}; see the book \cite{galves-loch-pouz2024} for a general overview. The time instants
\begin{equation}\label{spiketimes}
0\leq T^{i}_{1}<T^{i}_{2}<\ldots
\end{equation}
represent the \emph{spikes} of the neuron $i \in I$. The \textit{intensity} of neuron $i \in I$ depends on an underlying stochastic process, its \textit{membrane potential} $U^{i}$. The dynamics of the membrane potential depends on the physical connections, between the neurons, called \emph{synapses}. From the mathematical point of view, synapses correspond to positive elements of two matrices with \textit{nonnegative} entries 
\begin{equation}\label{synmatrix}
(w^{j \to i}_{+}: (j,i) \in I^2), \quad (w^{j \to i}_{-}: (j,i) \in I^2), 
\end{equation}
both with zero diagonal elements $w^{i \to i}_{\pm}=0,  i \in I$, 
called the matrices of \textit{excitatory and inhibitory synaptic weights}, respectively. If $w^{j \to i }_{+} > 0 $ (respectively $w^{j \to i}_{-} > 0 $), neuron $j$ has an {\it excitatory} (respectively {\it inhibitory}) effect on neuron $i$, equivalently $j$ is an element of the \textit{synaptic excitatory neighborhood} $\mathcal {V}^{i}_{+}$ (respectively \textit{synaptic inhibitory neighborhood} $\mathcal {V}^{i}_{-}$), defined by
\begin{equation}\label{neighbo}
\mathcal {V}^{i}_{+}=\{j: w^{j \to i }_{+} > 0\}, \quad (\mathcal {V}^{i}_{-}=\{j: w^{j \to i }_{-} > 0\}). 
\end{equation}
It is assumed that $\mathcal V_{+}^i \cap \mathcal V_{-}^i=\emptyset$. 
The set $\mathcal {V}^i=\mathcal V_{+}^i \cup \mathcal V_{-}^i$ is called the \textit{synaptic neighborhood} of the neuron $i \in I$. 

The membrane potential of neuron $i$ at time $t \geq 0$ is defined by
\begin{equation}\label{def:u}
U^i(t)=  u^i_0(t)\mathbf1_{\{t<T_1^i\}}+\sum_{j  \in \mathcal {V}^i_+} w^{j \to i}_+\int_{L^i(t)}^t H^i_+(t-s) N^{j}(ds)  -\sum_{j  \in {\mathcal {V}^i_-}} w^{j \to i}_-\int_{L^i(t)}^t H^i_-(t-s) N^{j}(ds),
\end{equation}
where
\begin{equation}
L^{i}(t)=\sup\{T^{i}_{n}\leq t: n \geq 1 \}\vee 0
\end{equation}
is the last spiking time of neuron $i$ up to time $t$ or $0$ in case there is none. Note that by computing the integrals w.r.t. $N^j$ in left open-right closed intervals,
the reset property to zero of its membrane potential, when a neuron spikes, is obvious. 

The following functions appear in \eqref{def:u}, assumed to be bounded and continuous:
\begin{itemize} 
\item the {\it initialization function} $u^i_0: [0,+\infty) \to \mathbb R$;
\item the {\it excitatory leakage function} $H^i_+: [0,+\infty) \to [0, +\infty) $;
\item the {\it inhibitory leakage function} $H^i_- : [0,+\infty) \to [0, +\infty) $;
\item and the {\it spiking rate function} $\phi^i: \R  \to ( 0, +\infty )$,
\end{itemize}
that determines the \emph{intensity} of the counting process $N^i$, characterized by
\begin{equation}\label{def:martingale}
\mE_{\mathbf u_0}\left( N^{i}(a,b]  \, |\,   \F_{a} \right)=\mE_{\mathbf u_0} \left(\int_a^b \phi^i (U^{i}(t-))dt|\,   \F_{a} \right), \quad 0\leq a <b
\end{equation}
where 
\begin{equation}\label{history}
\F_t=\sigma\big\{\ N^{\ell}(0,s], \, s\leq t, \, \ell\in I \big\}
\end{equation}
is the \emph{filtration history}.
Here $\mathbb P_{\mathbf u_0}$ is the probability measure on the spike process, with the initial vector of membrane potential functions equal to $\mathbf u_0=\{u^i_0, i \in I\}$.

The following assumptions are essential for the sequel.  
\begin{assumption}\label{h-bound} 
There exists a positive integer $d \geq 2$, such that for any  $i \in I$
$$
d \geq d_i:=|\mathcal V^{i}|+1.
$$

\end{assumption}
\begin{assumption}\label{phi} 
The functions $\phi^i$ are nondecreasing, such that for any $i \in I$
$$
  s \leq \inf_{u \in \mR}\phi^i(u) \leq \sup_{u \in \mR}\phi^i(u)\leq 1.
$$
for some $0<s<1$.
\end{assumption}
\noindent

\begin{assumption}\label{H-i}  There exist positive constants $\tau, T_{max}^+$, and $\psi, T_{max}^- $, such that, for any $i \in I$ 
$$
\phi^i(w^{j \to i}_+H^i_+(t))\geq \phi^i (0)+\tau,\,\,\,\, t \in [0, T_{max}^+], \,\,\, j \in \mathcal V^{i}_+,
$$
$$
\phi^i(-w^{j \to i}_-H^i_-(t))\leq \phi^i(0)-\psi t,\,\,\,\, t \in [0, T_{max}^-], \,\,\, j \in \mathcal V^{i}_-.
$$
\end{assumption}
The apparently more general situation in which the unitary upper bound for the functions $\phi^i$ in \textbf{Assumption \ref{phi}} is replaced by an arbitrary positive constant $\beta$ can be reduced to \textbf{Assumption \ref{phi}} simply by rescaling $N^i$ as $N^i(\cdot \beta)$. Then, the function $\phi^i$ must be divided by $\beta$, so it is easy to reformulate \textbf{Assumption \ref{H-i}} for this rescaled intensity function.

Observe that by decreasing $T^+_{max}$($T^-_{max}$), one is allowed in general to increase $\tau$ (and~$\psi$). Moreover, \textbf{Assumption \ref{phi}} and \textbf{Assumption \ref{H-i}} entail the following relations 
\begin{equation}\label{twothreebound}
s+\tau \leq 1, \quad s+\psi T^-_{max}\leq 1 .
\end{equation}
It is readily seen that, for  continuously differentiable $\phi^i$ on $\mathbb {R}$, $H^i_+$ and $H^i_-$ on $(0,+\infty)$, with $H^i_+(0)>0$ and $H^i_-(0)=0$, the two inequalities in \textbf{Assumption \ref{H-i}} are equivalent to
\begin{equation}\label{contdiff1}
w^{j \to i}_+\int_0^t (D\phi^i) (w^{j \to i}_+H^i_+(s))(DH^i_+)(s)ds+\phi^i(w^{j \to i}_+H^i_+(0))-\phi^i(0)\geq \tau,\,\, t \in [0,T^+_{max}]
\end{equation}
and
\begin{equation}\label{contdiff2}
{w^{j \to i}_-}\int_0^t (D\phi^i) (-w^{j \to i}_-H^i_-(s))(DH^i_-)(s)ds \geq \psi t,\,\, t \in (0, T^-_{max}],
\end{equation}
respectively, where derivatives w.r.t. the variable $s$ are indicated by the symbol $D$. Now, if $D\phi^i$ is strictly positive, \eqref{contdiff1} holds for suitably small values of $\tau$ and $T^+_{max}$, and, with the additional assumption that $(DH^i_-)(0+)$ is positive, \eqref{contdiff2} holds for suitably small values of $\psi$ and $T^-_{max}$.

In De Santis et al. \cite{EAGM} the same problem was studied assuming  $H^i_+$ constant and $T^+_{max}=+\infty$, and analogously for the inhibitory case. The main motivation for the present paper is to investigate a different model for the inhibitory connections, represented by the second display of \textbf{Assumption \ref{H-i}}. In Appendix \ref{sec:relevant} we will present a biologically motivated example where a model of this kind is appropriate. 

Notice that \textbf{Assumption \ref{phi}} does not exclude the particular cases $\phi^i(0)=s$ or $\phi^i(0)=1$: taking \textbf{Assumption \ref{H-i}} into account, in these cases either $\mathcal{V}^i_-=\emptyset $ or  $\mathcal{V}^i_+=\emptyset $, respectively: all the neurons in the synaptic neighborhood of neuron $i$ either excite or inhibit it. If both $\mathcal{V}^i_+$ and $\mathcal{V}^i_-$ are empty, it means that neuron $i$ spikes like a Poisson process with rate $\phi^i(0)$ (after its first spike).

We warn the reader that while the constants $d$, $s$, $\tau$, $T_{max}^{\pm}$,  $\psi$ (and $\beta$, see the comment after \textbf{Assumption \ref{phi}}), are needed to construct the test statistics, this is not the case for the values of $\phi^i(0)$, for $i \in I$, which are not assumed to be known. Despite the fact that the model is overparametrized, since different pairs $(\tau, T_{max}^+)$, $(\psi, T_{max}^-)$, $(w_+^{j \to i}, H^i_+)$ and $(w_-^{j \to i}, H^i_-)$ fit the assumptions, the positivity of the weights $w^{j \to i}_{+}$ and $w^{j \to i}_{-}$ can be inferred from data. In other words, the null hypothesis that neuron $j$ has no outgoing synapse pointing towards neuron $i$ can be consistently detected, against the two one-sided alternatives that a synapse is present, either excitatory or inhibitory; but in the latter case some additional conditions on the parameters of the network are needed.

The two test statistics $Ex_T^{j \to i} (\Delta)$ and $In_T^{j \to i} (\Delta,r)$ constructed for the excitatory and the inhibitory test depend not only on the \textit{length of the window of observation} $T>0$, but they require the choice of some time slot unit $\Delta$, separately for the excitatory and inhibitory case; additionally $In_T^{j \to i} (\Delta, r)$ requires also the choice of a \textit{waiting constant} $r\geq 0$, which, for notational convenience, is set to $0$ in the excitatory case. 

In order to be used for the test procedure, the time slot unit $\Delta$ has to be \textit{acceptable} for the excitatory test.  For an inhibitory test $\Delta$ has to be $r$-\textit{acceptable}, for some chosen value of the waiting constant $r\geq 0$ which is \textit{good}, which means precisely that $r$-acceptable time slot units exist. Indeed, the main difference between the test for excitatory and inhibitory effects is that in the former case acceptable time slot units always exist, provided they are small enough, whereas in the latter a good $r$ may fail to exist: some sufficient conditions for its existence will be presented. 

Given an acceptable time slot unit $\Delta$, the test of the null hypothesis that $j$ is not a neighbor of $i$, against the alternative that $j$ is an excitatory neighbor of $i$, will refuse when 
\begin{equation}\label{excitatest}
Ex_T^{j \to i}(\Delta) > \xi^{j \to i}_+,
\end{equation}
where $\xi^{j \to i}_+$ is a $\Delta$-\emph{admissible} positive threshold, to be chosen inside a certain non-empty interval (depending on $\Delta$). Likewise, for a good $r \geq 0$, and an $r$-acceptable time slot unit $\Delta$,  the test of the same null hypothesis, against the alternative that $j$ is an inhibitory neighbor of $i$, will refuse when 
\begin{equation}\label{inhibitest}
In_T^{j \to i}(\Delta, r) < \xi^{j \to i}_-,
\end{equation}
where  $\xi^{j \to i}_-$ is an $(r, \Delta)$-\emph{admissible} negative threshold, to be chosen inside a certain non-empty interval (depending on  $r$ and $\Delta$). The choice of these two thresholds determines the following probabilities of error:
\medskip

\noindent  \emph{the probability of false detection of an excitatory neighbor}
\begin{equation}\label{Err1}
\mathbb P_{\mathbf{u}_0}\big(Ex_T^{j \to i}(\Delta) > \xi^{j \to i}_+\big),\,\,\, \textit { for } j \notin \mathcal V^i,
\end{equation}
  \emph{the probability of missed detection of an excitatory neighbor}
\begin{equation}\label{Err2}
\mathbb P_{\mathbf{u}_0} \big(Ex_T^{j \to i}(\Delta) \leq  \xi^{j \to i}_+\big),\,\,\, \textit { for }
j \in \mathcal V^i_+,
\end{equation}
  \emph{the probability of false detection of an inhibitory neighbor}
\begin{equation}\label{Err3}
\mathbb P_{\mathbf{u}_0} \big(In_T^{j \to i}\big(\Delta,r) < \xi^{j \to i}_-\big), \,\,\, \textit { for } j \notin \mathcal V^i,
\end{equation}
and  \emph{the probability of missed detection of an inhibitory neighbor}
\begin{equation}\label{Err4}
\mathbb P_{\mathbf{u}_0} \big(In_T^{j \to i}(\Delta, r) \geq \xi^{j \to i}_-\big), \,\,\, \textit { for } j \in \mathcal V^i_-.
\end{equation}

The following theorem summarizes the main result of the paper.

\begin{theorem}\label{principal} Under \emph{\textbf{Assumptions \ref{h-bound}$\mathbf{-}$\ref{H-i}}}, 
irrespectively of the initial vector of potential functions $\mathbf{u}_0$, 

\noindent
$\bullet$ for any acceptable time slot unit $\Delta$ 
and any $\Delta$-admissible threshold $\xi^{j \to i}_+$
the probabilities of error \eqref{Err1} and \eqref{Err2} vanish exponentially in $T$, at an explicitly computable rate;

\noindent
$\bullet$ for any good $r \geq 0$, any $r$-acceptable time slot unit $\Delta$,  and any $(r,\Delta)$-admissible threshold $\xi^{j \to i}_-$, the probabilities of error \eqref{Err3} and \eqref{Err4} vanish exponentially in $T$, at an explicitly computable rate.
\end{theorem}

Here is the plan of the paper. In Section~\ref{sec:target-bounds},  the fundamental bounds for the probabilities of "target" events are presented, together with the corresponding results on the existence of acceptable and $r$-acceptable time slot units.
In Section~\ref{sec:ratio-estim}, the frequency counters of the occurrence of the target events during the observation of the network are analyzed from the point of view of large deviations. In Section~\ref{sec:ratio-statistics}, the statistics for the detection of an excitatory and inhibitory neighbor are studied, allowing to establish Theorem \ref{principal}. In the excitatory case, the analysis allows to generalize the results appeared in De Santis et al. \cite{EAGM}, where the first half of Theorem \ref{principal} was already proved under stronger assumptions. Moreover, additional results concern a particular choice of the thresholds $\xi^{j \to i}_+$ and $\xi^{j \to i}_-$ are presented, which allow to obtain rather simple upper bounds for all the error rates, that in principle can be maximized in $\Delta$ (and $r$, in the inhibitory case).

A particularly attractive example in which all the assumptions stated in the introduction are satisfied is presented in Appendix~\ref{sec:relevant}. For the reader's benefit, all the proofs are collected in Appendix~\ref{sec:proofs}.

\section{Bounds on the probabilities of the target events and on their frequency of occurrence}\label{sec:target-bounds}

From now on, we focus on a specific pair of distinct neurons, say $i=1$ and $j=0$, that will not appear in the notations anymore. We refer to 
\begin{equation}\label{hypotheslist}
\mathcal H_0 : 0\notin \mathcal V^1, \quad \mathcal H_+: 0 \in \mathcal V^1_+, \quad \mathcal H_-: 0 \in \mathcal V^1_-,
\end{equation} 
as the \emph{null}, the \emph{excitatory} and the \emph{inhibitory hypothesis}, respectively. 

In order to define the test statistics, we introduce some \textit{target events} occurring 
in certain non-overlapping \textit{time slots}, whose length is proportional to the time slot unit $\Delta$.
In the inhibitory framework, the time slots also need
a relevant modification to make visible a delay in the inhibitory effect of the spikes of a neighbour.

In order to introduce the sequence of time slots, generated by the time slot unit $\Delta >0$, we define for $k\geq 0$, $r\geq 0$
\begin{align*}
\theta_{k,0}& := 2k\Delta, \quad \theta_{k,1}:= (2k+1)\Delta; 
\\
\theta_{k,0}^r&:= (3+r)k\Delta, \quad \theta_{k,1}^r:= \{(3+r)k+1\}\Delta,  
\\ \theta_{k,2}^r&:= \{(3+r)k+2\}\Delta, \quad \theta_{k,3}^r:= \{(3+r)k+2+r\}\Delta. 
\end{align*}
For any $k\geq 0$ the time slot $\left( \theta_{k,0}, \theta_{k+1,0}\right]$  has length $2\Delta$,  and for any  $r \geq 0$ the time slot $\big(\theta_{k,0}^r,\theta_{k+1,0}^r\big]$ has length $(3+r) \Delta$. 

The following events are used to estimate the \textit{reference spiking rate} $\phi^1(0)$ of neuron $1$: for any $k=0,1, 2, \ldots$ 
\begin{equation}\label{eventoA0k}
A_{k}(\Delta):=\big\{ N^{1}\left( \theta_{k,0}, \theta_{k,1} \right] >0 \big\},
\end{equation}
\begin{equation}\label{eventoB0k}
B_{k}(\Delta):=A_{k}(\Delta) \cap \big\{ N^{1}\left( \theta_{k,1}, \theta_{k+1,0}\right] >0   \big\}.
\end{equation}

The following events are introduced to estimate the possible synaptic influence of $0$ on $1$; for any $k=0, 1, 2, \ldots$ and $r \geq 0$
\begin{equation}\label{eventoC0kr}
C_{r,k}(\Delta):=\big\{ N^{1}\big(\theta_{k,0}^r,\theta_{k,1}^r\big]  >0, N^0 \big(\theta_{k,1}^r,\theta_{k,2}^r\big]  >0 \big\},
\end{equation}
\begin{equation}\label{eventoD0kr}
D_{r,k}(\Delta):=C_{r,k}(\Delta)\cap \big\{ N^1 \big(\theta_{k,3}^r,\theta_{k+1,0}^r\big]>0\big\}.
\end{equation}

When $r=0$, the event $D_{r,k}(\Delta)\setminus C_{r,k}(\Delta)$ refers to times adjacent to those involved in $C_{r,k}(\Delta)$, since $\theta_{k,2}^0=\theta_{k,3}^0$. This is always the case for the detection of \textit{excitatory} effects.
On the contrary, for the detection of the possible \textit{inhibitory} effect of $0$ on $1$, there is a waiting interval of length $r\Delta$, needed to make this effect visible, for $r >0$. However, there are situations in which the inhibitory effect is so strong that a waiting interval is not necessarily required for its detection, and $r=0$ is a good choice.
  
The first step for the construction of the statistics $Ex_T(\Delta)$ and $In_T(\Delta,r)$ consists of establishing the proposition that follows. It provides bounds for \emph{conditional rates}, that in rough form state that,
 for $\Delta$ small enough and up to terms of order $\Delta$,
\begin{equation}\label{spontrat}
\Delta^{-1} \mP_{\mathbf {u_0}} \big( B_k(\Delta)|A_k(\Delta)\big)=\phi^1(0),
\end{equation}
and if the null hypothesis holds, for $r \geq 0$, it holds as well
\begin{equation}\label{nullrat}
\Delta^{-1} \mP_{\mathbf {u_0}} \big( D_{k,r}(\Delta)|C_{k,r}(\Delta)\big)=\phi^1(0).
\end{equation}
Moreover, if the excitatory hypothesis holds, 
\begin{equation}\label{excitrat}
\Delta^{-1} \mP_{\mathbf {u_0}} \big( D_{k,0}(\Delta)|C_{k,0}(\Delta)\big)\geq\phi^1(0)+\tau,
\end{equation}
and if the inhibitory hypothesis holds, for $r \geq 0$,
\begin{equation}\label{inhibitrat}
\Delta^{-1} \mP_{\mathbf {u_0}} \big( D_{k,r}(\Delta)|C_{k,r}(\Delta)\big)\leq\phi^1(0)+(r+\tfrac{1}{2})\psi\Delta.
\end{equation}

In order to provide quantitative bounds for the above limit relations,
we need to introduce the following quantities:
\begin{equation}\label{pii}
P_0(s):=d(1-s)+1/2+2d/s, \qquad 
\end{equation}
and for $r \geq 0$,
\begin{equation}\label{Delta-b-r}
P_1(r;s):=d(1-s)+1/2+d(3+r)/s^2,
\quad \Delta^{\pm}(r;s,T^{\pm}_{max}):=P_1^{-1}(r;s) \wedge T^{\pm}_{max}/(r+2)
\end{equation}
\begin{equation}\label{cuzero} 
Q_0^{\pm}(r;s,T^{\pm}_{max}):=d\Big\{(1+s)\mathcal{E}_{1}\big(d(1+s) \Delta^{\pm}(r;s,T^{\pm}_{max})\big)-(1-s^{3})(1-s)\Big\}/s^3,
\end{equation}
\begin{equation}\label{cuuno}
Q_1^{\pm}(r;s,T^{\pm}_{max}):=d\Big\{[1+(2+r)s]\mathcal{E}_{1}\big(d[1+(2+r)s]\Delta^{\pm}(r;s,T^{\pm}_{max})\big) -(1-s^4)(1-s)\Big\}/s^4,
\end{equation}
\noindent
where 
\begin{equation}\label{mittag}
\mathcal{E}_{1}(x):=(\exp{x}-1)/x, \quad x>0.
\end{equation}
Notice that $\mathcal{E}_{1}$ is an increasing function that tends to $1$ as $x \to 0+$.
\\

In all the above quantities only the dependence on $r$ will be kept, this being a parameter for the detection algorithm for the inhibitory test.
Moreover, since $r=0$ is compulsory when the option ~$+$ is chosen for the choice $\pm$, in this case we remove this value from the notation, writing simply 
\begin{center}
$\Lambda^+=\Lambda^+(0),\;\; Q_0^+=Q_0^+(0)$,\; and \; $Q_1^+=Q_1^+(0)$.
\end{center}

\begin{prop}\label{linearized} 
The following bounds hold for $k=0,1,2, \ldots$, regardless of 
$\mathbf {u_0}$.\\
$\bullet$ For any $0<\Delta<\Delta^+$, \\
\begin{equation}\label{INEQ-PBA-lower}
   \phi^1(0) \left(1-P_0\Delta\right)  \leq \Delta^{-1} \mP_{\mathbf {u_0}} \big( B_k(\Delta)|A_k(\Delta)\big)\leq \phi^1(0) \left(1+Q_0^{+}\Delta\right); 
\end{equation}
in addition, if the excitatory hypothesis holds,
\begin{equation}\label{INEQ-L3-PDC-lower-inV+-lower}
  \big(\phi^1(0)+\tau\big) \left(1-P_1(0)\Delta\right)\leq \Delta^{-1}\mP_{\mathbf {u_0}} \big( {D}_{0,k}(\Delta)\big|{C}_{0,k}(\Delta)\big),
\end{equation}
whereas if the null hypothesis holds,
\begin{equation}\label{PDC-upper-noint}
\Delta^{-1}\mP_{\mathbf {u_0}} \big( {D}_{0,k}(\Delta)|{C}_{0,k}(\Delta)\big) \leq \phi^1(0) \left(1+Q_1^+\Delta\right).  
\end{equation}

\noindent $\bullet$ For $r\geq 0$, $0 <\Delta < \Delta^-(r)$,  
\begin{equation}\label{INEQ-PBA-upper-in}
 \phi^1(0) \left(1-P_0\Delta\right)  \leq \Delta^{-1} \mP_{\mathbf {u_0}} \big( B_k(\Delta)|A_k(\Delta)\big)\leq \phi^1(0) \left(1+Q_0^{-}(r) \Delta\right);
\end{equation}
in addition, if the inhibitory hypothesis holds,
\begin{equation}\label{INEQ-L3-PDC-upper-inV-}
\Delta^{-1}\mP_{\mathbf {u_0}} \big( {D}_{r,k}(\Delta)|{C}_{r,k}(\Delta)\big)\leq 
\left(\phi^1(0)   -   (r+\tfrac{1}{2}) \psi \Delta\right) \left(1+Q_1^-(r)\Delta\right),
\end{equation}
whereas if the null hypothesis holds,
\begin{equation}\label{PDC-lower-noint}
\phi^1(0) \left(1-P_1(r)\Delta \right) \leq
 \Delta^{-1}\mP_{\mathbf {u_0}} \big( {D}_{r,k}(\Delta)|{C}_{r,k}(\Delta)\big).
\end{equation}

\end{prop}
\noindent
The next  result is easily deduced from
the previous one, using the convenient shorthand notation
$$\tilde r=r+\tfrac {1}{2},\quad r \geq 0.
$$
For its statement, the following linear functions needs to be defined
\begin{align}\label{l+u+}
&l^+(x)=\big(P_0+Q_1^+\big)x,\qquad  u^+(x)=\tau-\Big(P_1(0)+(1-\tau)Q_0^+\Big)x, 
\\
&l^-(x;r)=\big(P_0+Q_1^-(r)-\tilde r \psi\big)-\tilde r \psi Q_1^-(r)x,\label{l-}
\end{align}
and the constant
\begin{equation}\label{u-}
u^-(r)=-\big(P_1(r)+Q_0^-(r)\big).
\end{equation}

\begin{corollary}\label{differences}
The following bounds hold for $k=0,1,2, \ldots$, regardless of 
$\mathbf {u_0}$.\\
$\bullet$ For  any $0 <\Delta < \Delta^+$,
if the excitatory hypothesis holds,  then

\begin{equation}\label{normal2}
     u^+\left(\Delta\right) \leq 
\frac {1}{\Delta} \left \{\mP_{\mathbf {u_0}} \big( {D}_{0,k}(\Delta)|C_{0,k}(\Delta)\big) -
\mP_{\mathbf {u_0}} \big( B_k(\Delta)|A_k(\Delta)\big)\right \};
\end{equation}  
\\
whereas if the null hypothesis holds,  then  
\begin{equation}\label{normal0}
\frac {1}{\Delta} \left \{\mP_{\mathbf {u_0}} \big( {D}_{0,k}(\Delta)|C_{0,k}(\Delta)\big) -
\mP_{\mathbf {u_0}} \big( B_k(\Delta)|A_k(\Delta)\big)\right \} \leq  l^+\left(\Delta \right).
\end{equation}
\\
$\bullet$ For any  $r \geq 0$ and $0 <\Delta < \Delta^-(r)$, if the inhibitory hypothesis holds, then 
\begin{equation}\label{normal3}
\frac {1}{\Delta^2} \left \{\mP_{\mathbf {u_0}} \big( {D}_{r,k}(\Delta)|C_{r,k}(\Delta)\big) -
\mP_{\mathbf {u_0}} \big( B_k(\Delta)|A_k(\Delta)\big)\right \}
 \leq 
l^-\left(\Delta;r\right),
\end{equation}
\\
whereas if the null hypothesis holds,  then  
\begin{equation}\label{normal1}
u^-(r)\leq \frac {1}{\Delta^2} \left \{\mP_{\mathbf {u_0}} \big( {D}_{r,k}(\Delta)|C_{r,k}(\Delta)\big) -
\mP_{\mathbf {u_0}} \big( B_k(\Delta)|A_k(\Delta)\big)\right \}.
\end{equation}
\end{corollary}

We are now ready to give the following

\begin{definition}\label{acceptable} A time slot unit $0<\Delta < \Delta^+$ is \emph{acceptable} to detect the excitatory hypothesis from the null, when
\begin{equation}\label{excit}
l^+(\Delta) <u^+(\Delta)\Leftrightarrow \Delta < \left(\frac {\tau}{P_0+P_1(0)+(1-\tau)Q_0^++Q_1^+}\wedge \frac {T^+_{max}}{2}\right)=:\Delta^+_*.
\end{equation}
In addition, for an acceptable time slot unit $\Delta$, a threshold $\xi$ is \emph{admissible} if it lies within the following admissible interval 
\begin{equation}\label{excite-def}
\xi \in \big( l^+(\Delta),u^+(\Delta)\big).
\end{equation}
\\
Likewise, for $r\geq 0$, the time slot unit $0<\Delta<\Delta^-(r)$ is \emph{$r$-acceptable} to detect the inhibitory hypothesis from the null, when 
\begin{equation}\label{inhibit}
l^-(\Delta,r)<u^-(r)  \Leftrightarrow \Delta^-_*(r):=\left(\frac {P_0+P_1(r)+Q_0^-(r)+Q_1^-(r)-\tilde r\psi}{\tilde r \psi Q_1^-(r)}\vee 0\right) < \Delta < \Delta^-(r).
\end{equation}
\\
Finally, for any $r$-acceptable time slot unit $\Delta$, a threshold $\xi$ is $(r, \Delta)$-\emph{admissible} if it lies within the following admissible interval 
\begin{equation}\label{admiss2}
\xi \in \big( l^-(\Delta,r),u^-(r)\big) 
\end{equation}
\end{definition}
\noindent
 
The existence of an  $r$-acceptable $\Delta$ means that $r$ is \emph{good}, and from the r.h.s.\@ of \eqref{inhibit}, this happens for $\Delta^-_*(r)<\Delta^-(r)$. The existence of a good $r$ is not always guaranteed. This is certainly ensured in case $\Delta^-_*(r)=0$. The following result tells us more about this and related issues, for the case of inhibitory detection.
\begin{prop}\label{new} For the existence of a good $r \geq 0$:
\\
$\bullet$ it is necessary that
\begin{equation}\label{forgotten}
\psi \in \left(d/s^2, (1-s)/T^-_{max}\right);
\end{equation} 
\\
$\bullet$ it is sufficient that
\begin{equation}\label{limineq-statement}
\psi \in \left(\{\mathcal E_1(sT^-_{max})+s\}/\{T^-_{max}\mathcal E_1(sT^-_{max})+s^3/d\},(1-s)/T^-_{max}\right),
\end{equation}
and in this case $r$ is good provided it is large enough.
\\
$\bullet$ 
for a fixed $s \in (0,1)$, the interval in \eqref{limineq-statement} is non-empty provided $T^-_{max}$ is small enough;
\\
$\bullet$
if $\psi$ is large enough (hence $T^-_{max}$ is small enough), then $\Delta_*^-(r)=0$ for any $r\geq 0$.
\end{prop}

\section{The ratio estimators}\label{sec:ratio-estim}
For $n>0$ real, the following \textit{frequency counters} are defined
\begin{equation}\label{counterAB}
S^A_n(\Delta):=
\sum_{k=0}^{\lceil n \rceil-1} \mathbf{ 1}_{A_{k} (\Delta)}, \qquad
S^B_n(\Delta):=
\sum_{k=0}^{\lceil n \rceil -1} \mathbf{ 1}_{B_{k}(\Delta)},
\end{equation}
\begin{equation}\label{counterCD}
S^C_n(\Delta,r):=
\sum_{k=0}^{\lceil n \rceil-1} \mathbf{ 1}_{C_{r,k}(\Delta)}, \qquad
S^D_n(\Delta,r):=
\sum_{k=0}^{\lceil n \rceil -1} \mathbf{ 1}_{D_{r,k}(\Delta)},
\end{equation}
together with the \textit{inverse processes}, defined for $m>0$,
\begin{equation}\label{invA}
T^A_m(\Delta):=
\inf \{ n>0: S^A_n(\Delta)=\lceil {m} \rceil\}, 
\end{equation}
\begin{equation}\label{invC}
T^C_m(\Delta,r):=\inf  \{ n>0 : S^C_n(\Delta, r)=\lceil {m} \rceil\}.
\end{equation}
Notice that, despite the frequency counters and the inverse processes being defined for any positive real parameter, they both take integer values.
\\
These processes allow to construct the \textit{ratio estimators}
\begin{equation}\label{ratiobis}
R^{B|A}_m(\Delta):=S^B_{T^A_m(\Delta)}(\Delta)/\lceil m \rceil,
\,\, R^{D|C}_m(\Delta,r):=S^D_{T^C_m(\Delta, r)}(\Delta, r)/\lceil {m} \rceil, \quad m >0,
\end{equation}
which are roughly speaking asymptotically unbiased estimators, as $\Delta$ vanishes, of the conditional probabilities
\begin{equation}\label{provisionale}
\mP_{\mathbf {u_0}} \big( {B}_{k}(\Delta)\big|{A}_{k}(\Delta)),
\qquad
\mP_{\mathbf {u_0}} \big( {D}_{r,k}(\Delta)\big|{C}_{r,k}(\Delta)),
\end{equation}
\noindent
respectively. Indeed, the following bounds are the statistical counterparts of those appearing in Proposition \ref{linearized}. 
\begin{prop}\
    \label{necset} Regardless of the initial membrane potential function $\mathbf {u_0}$, for $m>0$ real and $\gamma \in (0,1)$, the following hold: 

\bigskip
\noindent
for $r \geq 0$ and any time slot unit $0<\Delta <\Delta^{\pm}(r)$, 

\medskip
\noindent
\textbf{(lower bound for the spiking activity of~$1$ at its reference potential)} 
\begin{equation}\label{lowerboundfree}
\mathbb{P}_{\mathbf {u_0}} \left ( {R^{B|A}_{m}(\Delta)}\leq \phi^1(0)  \Delta\left(1-P_0 \Delta\right) (1-\gamma)\right) \leq
\exp\left \{-m\gamma^2s\Delta\left(1-P_0\Delta\right)/2\right \},
\end{equation}

\medskip
\noindent and
\textbf{(upper bound for the spiking activity of $1$ at its reference potential)} 
\begin{equation}\label{upperboundfree}
\mathbb {P}_{\mathbf {u_0}}  
\left ( { R^{B|A}_m(\Delta)} \geq \phi^1(0) \Delta(1+Q_0^{\pm}(r)\Delta) (1+\gamma) \right )
\leq \exp \left \{-m\gamma^2s \Delta\left(1+Q_0^{\pm}(r)\Delta\right)/3\right \}.
\end{equation}

\bigskip
\noindent
For $0<\Delta < \Delta^{+}$, if the excitatory hypothesis holds 
\textbf{(lower bound for~$j$ exciting~$i$)} 
\begin{equation}\label{lowerboundex}
\mathbb{P}_{\mathbf {u_0}} \left( {R^{D|C}_{m}(\Delta, 0)}\leq (\phi^1(0) +\tau)\Delta(1-P_1(0)\Delta)(1-\gamma)\right)\leq \exp \left \{-m\gamma^2 s \Delta(1-P_1(0)\Delta)/2\right \}
\end{equation}

\medskip
\noindent
and if the null hypothesis holds \textbf{(upper bound for $j$ not affecting $i$)} 
\begin{equation}\label{upperboundex}
\mathbb{P}_{\mathbf {u_0}} \left(  {R^{D|C}_{m}(\Delta, 0)}\geq  \phi^1(0)\Delta \left(1+Q_1^+\Delta\right)(1+\gamma)\right)\leq \exp\left \{-m\gamma^2s\Delta \left(1+Q_1^+\Delta\right)/3\right \}.
\end{equation}

\bigskip
\noindent
Finally, for $r > 0$ and $0<\Delta < \Lambda^{-}(r)$, if the inhibitory hypothesis holds 

\medskip
\noindent 
\textbf{(upper bound for $j$ inhibiting $i$)}
$$
\mathbb{P}_{\mathbf {u_0}} \left( {R^{D|C}_{m}(\Delta, r)}\geq (\phi^1(0)-\tilde r\psi \Delta)\Delta(1+Q_1^-(r)\Delta) (1+\gamma)\right)
$$
\begin{equation}\label{upperboundin}
\leq \exp \left \{-m\gamma^2 s \Delta \left(1+Q_1^-(r)\Delta\right)/3\right \},
\end{equation}

\medskip
\noindent
and if the null hypothesis holds \textbf{(lower bound for $j$ not affecting $i$) } 
\begin{equation}\label{lowerboundin}
\mathbb{P}_{\mathbf {u_0}} \left({R^{D|C}_{m}(\Delta, r)}\leq\phi^1(0)\Delta\left(1-P_1(r)\Delta\right)(1-\gamma)\right)\leq \exp \left \{ -m\gamma^2s \Delta\left(1-P_1(r)\Delta\right)/2\right \}.
\end{equation}
\end{prop}
\noindent
For $r\geq 0$ and $\Delta>0$, Proposition \ref{necset} suggests a common estimator of the differences
\begin{equation}\label{target}
\mP_{\mathbf {u_0}} \big( {D}_{r,k}(\Delta )|{C}_{r,k}(\Delta)\big) -\mP_{\mathbf {u_0}} \big( B_k(\Delta )|A_k(\Delta )\big), \quad k=0,1,2,\ldots,
\end{equation}
computed on the observation window $[0,T]$, which is given by
\begin{equation}\label{provisionali}
R^{D|C}_{m}(\Delta,r)-R^{B|A}_{m}(\Delta),
\end{equation}
for a suitable choice of $m$. There is no physical reason to choose the same $m$ in both ratio estimator, just the sake of mathematical simplicity. In any case, the estimator \eqref{provisionali} needs a correction, due to the fact that a fixed number of events of the form $A_k(\Delta)$ or $C_{k,r}(\Delta)$ could not be achieved, irrespectively of the length of the interval $(0,T]$. More generally, when the number of occurrences of those events are considered to be too small, we declare the detection experiment to be a failure. 

Thus, for any $c \in (0,1)$, and $m_0(T,\Delta,r)$, $n_i(T, \Delta, r)$, $i=0,1$, suitably chosen, the event 
\begin{align}\notag
{F_T(\Delta, r,c)}:=&
\big\{S^C_{ n_1(T, \Delta,r)}(\Delta,r)\leq m_0(T, \Delta,r)(1-c)\big\}
\\&\bigcup\big\{S^A_{n_0(T,\Delta,r)}(\Delta)\leq m_0(T, \Delta, r)(1-c) \big\}\label{failure}
\end{align}
is defined to be a \textit{failure} of the experiment aimed to detect a synapse from $0$ to $1$. When a failure occurs, either for the excitatory or for the inhibitory test, the null hypothesis of absence of a synapse from $0$ to $1$ is never rejected. The probability of failure can be bounded from above by means of the following proposition. 
\begin{prop}\label{fail}
    Regardless of the initial membrane potential function $\mathbf {u_0}$, for $n>0$ real, $0< \Delta < s^{-1}$, and $c\in (0,1)$, the following estimates hold: 

\medskip
\textbf{(lower bound for the probability of failure due to the limited activity of $1$)}
\begin{equation}\label{counterA}
 \mathbb{P}_{\mathbf {u_0}} \Big(S^A_{n}(\Delta)\leq n s \Delta
\left(1-s \Delta/2\right)\big(1-c\big) \Big)   \leq \exp\left\{-nc^2s \Delta
\left(1-s \Delta/2\right)/2\right\} 
\end{equation}
\textbf{(lower bound for the probability of failure due to the limited joint activity of $0$ and $1$)}
\begin{equation}\label{counterC}
\mathbb{P}_{\mathbf {u_0}} \Big(S^C_{n}(\Delta,r)\leq n s^2 \Delta^2
\left(1-s \Delta/2\right)^2\big(1-c \big) \Big)\leq \exp\left\{- nc^2s^2 \Delta^2
\left(1-s\Delta/2\right)^2/2 \right\}
\end{equation}
\end{prop}
By setting in \eqref{counterC} 
\begin{equation}\label{en1en0}
n=n_1(T, \Delta, r):=T/[(3+r) \Delta], 
\end{equation}
the maximum number of disjoint slots of length $(3+r)\Delta$ overlapping the observation window $(0,T]$, \eqref{counterC} becomes
\begin{equation}\label{counterCbis}
\mathbb{P}_{\mathbf {u_0}} \left(S^C_{n_1}(\Delta,r)\leq m_0
\big(1-c \big) \right)\leq \exp\left(- m_0 c^2/2\right)
\end{equation}
with
\begin{equation}\label{wanted0}
m_0=m_0(T,\Delta,r):=s^2\Delta T\left(1-s \Delta/2\right)^2/(3+r).
\end{equation}
On the other hand, it is immediately verified that by setting 
\begin{equation}\label{en1en0bis}
n=n_0(T,\Delta,r):=s\Delta \left(1-s\Delta/2\right)n_1(T,\Delta,r)=sT\left(1-s \Delta/2\right)/(3+r),
\end{equation}
display \eqref{counterA} is turned into
\begin{equation}\label{counterAbis}
\mathbb{P}_{\mathbf {u_0}} \left(S^A_{n_0}(\Delta,r)\leq m_0
\big(1-c \big) \right)\leq \exp\left\{- m_0c^2/2\right\}.
\end{equation}
It is worth observing that the event in the above display concerns the activity of the network in the interval $(0,T]$, since for any $r \geq 0$
$$
0<\Delta < 1/s<3/(2s)<(3+r)/(2s) \Rightarrow n_0<sT/(3+r) < T/(2\Delta),
$$
the rightmost expression being the maximum number of disjoint slots of length $2\Delta$ overlapping the observation window $(0,T]$. The consequence of this choice is that the occurrence of a failure due to the limited activity of $1$ is assessed on a time window that is shorter than the window of observation of the network. However this choice balances the two probabilities of failure \eqref{counterA} and \eqref{counterC}.

To summarize our findings, the following bound holds.
\begin{corollary}\label{failure2}
Regardless of the initial membrane potential function $\mathbf {u_0}$, for any $r \geq 0$, $0< \Delta < 1/s$ and $c\in (0,1)$, then
\begin{equation}\label{failure3}
\mathbb {P}_{\mathbf {u_0}} (F_T(\Delta,r,c)) \leq 2\exp \left \{-m_0(T, \Delta,r)c^2/2  \right \},
\end{equation}
where $m_0$ is given by \eqref{wanted0}.
\section{The bounds for the probability of error}\label{sec:ratio-statistics}

\end{corollary}
Now, let $\Delta$ be an acceptable time slot unit, and define
\begin{equation}\label{extest}
Ex_T(\Delta)=\Delta^{-1} \Big \{R^{D|C}_{(1-c)m_0(T,\Delta,0)}(\Delta, 0)-R^{B|A}_{(1-c)m_0(T, \Delta,0)}(\Delta)\Big \}\mathbf 1_{F_T(\Delta, 0,c)^c}.
\end{equation}
Likewise, for ${r\geq 0}$ good, and an $r$-acceptable time slot unit $\Delta$, define
\begin{equation}\label{intest}
In_T(\Delta,r):=\Delta^{-2} \Big \{R^{D|C}_{(1-c)m_0(T, \Delta, r)}(\Delta, r)-R^{B|A}_{(1-c)m_0(T, \Delta,r)}(\Delta)\Big \}\mathbf 1_{F_T(\Delta, 0,c)^c}.
\end{equation}

In the rest of the paper we turn our attention to the evaluation of the performances of the statistics \eqref{extest} and \eqref{intest} for the detection of a synapse from neuron $0$ to neuron $1$. First denote by $\Gamma^0(\Delta,\xi)$ the set of solutions $(\gamma_1, \gamma_2)\in (0,1)^2$ to the linear equation
    \begin{align}
\gamma_1\big(1+Q_1^+\Delta\big)+\gamma_2 \big(1-P_0\Delta\big)
=\xi-\ell^+(\Delta)=\xi-\big(Q_1^++P_0\big) \Delta, \label{firstlineq}
\end{align} 
and by $\Gamma^+(\Delta,\xi)$ the set of solutions $(\gamma_3, \gamma_4)\in (0,1)^2$ of the linear equation
\begin{equation}\label{secondlineq}
\gamma_3(1-P_1(0)\Delta)+\gamma_4(1-\tau)(1+Q_0^+ \Delta)
=u^+(\Delta)-\xi=\tau-\big(P_1(0)+(1-\tau)Q_0^+\big)\Delta -\xi. 
\end{equation}

Then we can state the following result.
\\
\begin{prop}\label{excite} 
For any acceptable time slot unit $\Delta$ and any $\Delta$-admissible threshold $\xi$, both the sets  $\Gamma^0(\Delta,\xi)$ and $\Gamma^+(\Delta,\xi)$ are non empty. Then, regardless of the initial membrane potential function $\mathbf {u_0}$, with $m_0=m_0(T,\Delta,0)$ defined in \eqref{wanted0} and any $c \in (0,1)$,
      \\ $\bullet$ if the null hypothesis holds
    \begin{align}\notag
&\mathbb P_{\mathbf{u}_0} \big(Ex_T(\Delta) > \xi\big) 
\
\\ \label{Errest1}
&\leq \inf_{(\gamma_1, \gamma_2)} \big \{\exp [- m_0
(1-c)\Delta (1+Q_1^+\Delta)\gamma_1^2/3]+\exp [-m_0(1-c)\Delta(1-P_0\Delta)\gamma_2^2/2]\big \},
\end{align}
the infimum being taken in $\Gamma^0(\Delta,\xi)$, which is non empty.
\\
$\bullet$  If the excitatory hypothesis holds
\begin{align}\notag  
&\mathbb P_{\mathbf{u}_0} \big(Ex_T(\Delta) \leq \xi \big) \leq 2\exp \{-c^2/2\}
\\ \label{Errest2}  
+&
 \inf_{(\gamma_3, \gamma_4)}
\{\exp [-m_0(1-c)\Delta(1-P_1(0)\Delta)\gamma_3^2/2]+
\exp [-m_0(1-c)\Delta(1+Q_0^+\Delta)\gamma_4^2/3]\},
\end{align} 
the infimum being taken in $\Gamma^+(\Delta,\xi)$, which is non empty.
\end{prop}
The previous result already implies the first statement of Theorem \ref{principal}; however the next result is more explicit, showing that a convenient choice of $\xi$, $c$, and $\gamma_k$, $k=1,2,3,4$, allows to obtain upper bounds in terms of a single exponential function in $\Delta$, that can be optimized, at least numerically.

For any acceptable time slot unit $\Delta$ define the weights
\begin{align}\label{A-B-Lambda}
\begin{array}{l}
\Lambda(\Delta)=\sqrt{3(1+Q_1^+\Delta)}+\sqrt{2(1-P_0\Delta)},\vspace{2mm}   
\\
\Xi(\Delta)=\sqrt{2(1-P_1(0)\Delta)}+(1-\tau)\sqrt{3(1+Q_0^+\Delta)},
\end{array} 
\end{align} 
appearing in the $\Delta$-admissibile threshold suggested for the time slot unit $\Delta$, 
\begin{equation}\label{sigmaplus}
\xi_+(\Delta):=\big\{\Lambda(\Delta)/(\Lambda(\Delta)+\Xi(\Delta))\big\} \cdot u^+(\Delta)+\big\{\Xi(\Delta)/(\Lambda(\Delta)+\Xi(\Delta))\big\} \cdot l^+(\Delta).
\end{equation}
With the help of the auxiliary function
\begin{equation}\label{width}
\zeta_+(\Delta):=(u^+(\Delta)-l^+(\Delta))/(\Lambda(\Delta)+\Xi(\Delta)),
\end{equation}
the error rate achieved by $\xi_+(\Delta)$ is bounded from below by
\begin{equation}\label{rate+}
\rho_+(\Delta):=\tanh \left \{\ln \big(1+2/[\Delta \zeta^{2}_+(\Delta)]\big)/4\right\}\left\{s \Delta \left (1-s \Delta/2\right) \zeta_+(\Delta)\right\}^2
/3,
\end{equation}
as precisely stated in the next result.

\begin{prop}\label{exestexc}
Let $\Delta$ be an acceptable time slot unit. Then
 \\ $\bullet$ when the null hypothesis holds
\begin{equation}\label{only1}
\mathbb P_{\mathbf{u}_0} \big(Ex_T(\Delta) > \xi_+(\Delta)\big)\leq 2 \exp\left \{-T\rho_+(\Delta)
\right \};
\end{equation}
$\bullet$ when the excitatory hypothesis holds
\begin{equation}\label{only2}
\mathbb P_{\mathbf{u}_0} \big(Ex_T(\Delta) \leq \xi_+(\Delta)\big)\leq 4 \exp\left \{-T\rho_+(\Delta) \right\}.
\end{equation}
\end{prop}

In order to present analogous results for the test against inhibitory alternatives, suppose that $r\geq 0$ is a good value of the waiting parameter, $\Delta$ is an $r$-acceptable time slot unit and $\xi$ is an $(r,\Delta)$-admissible threshold.
Define the set $\Sigma^0(r,\Delta,\xi)$ of solutions $(\sigma_1,\sigma_2) \in (0,1)^2$ to the linear equation
\begin{equation}\label{thirdlineq}
\sigma_1 \big(1-P_1(r)\Delta\big)+\sigma_2 \big(1+Q_0^-(r)\Delta\big)=(u^-(r)-\xi)\Delta=
-\big(Q_0^-(r)+P_1(r)+\xi\big)\Delta,
\end{equation} 
and the set $\Sigma^-(r,\Delta,\xi)$ of solutions $(\sigma_3,\sigma_4) \in (0,1)^2$ to the linear equation
$$
\sigma_3\big(1+Q_1^-(r)\Delta\big)\left(1-\tilde r \psi \Delta\right)+\sigma_4\big(1-P_0 \Delta\big)\\=(\xi-\ell^-(\Delta,r))\Delta
$$
\begin{equation}\label{fourthlineq}
=\left \{\xi -\left[Q_1^-(r)+P_0-\tilde r \psi-\tilde r \psi Q_1^-(r)\Delta\right]\right \}\Delta. 
\end{equation}
  \begin{prop} \label{inhibit-new} For $r\geq 0$ good, any $r$-acceptable time slot unit $\Delta$ and any $(r,\Delta)$-admissible threshold $\xi$,
both the sets $\Sigma^0(r,\Delta,\xi)$ and  $\Sigma^-(r,\Delta,\xi)$ are non empty. Moreover, regardless of the initial membrane potential function $\mathbf {u_0}$,  with $m_0=m_0(T,\Delta,r)$ as in \eqref{wanted0} and $c \in (0,1)$, 
  \\
 $\bullet$  when the null hypothesis holds, 
  \begin{align}\notag
&\mathbb P_{\mathbf{u}_0} \big(In_T(\Delta,r) < \xi\big) 
\
\\ \label{Errest3}
\leq &\inf_{(\sigma_1, \sigma_2)} \{\exp [- m_0
(1-c)\Delta^2 (1-P_1(r)\Delta)\sigma_1^2/2]+\exp [-m_0(1-c)\Delta^2 (1+Q_0^-(r)\Delta)\sigma_2^2/3]\Big \}
\end{align}
the infimum being taken in $\Sigma^0(r,\Delta,\xi)$, which is non empty.
\noindent
\\
$\bullet$ When the inhibitory hypothesis holds, 
 \begin{align}\notag
&\mathbb P_{\mathbf{u}_0} \big(In_T(\Delta,r) \geq \xi\big) \leq 2\exp \left \{-c^2m_0/2\right \}
\
\\ \label{Errest4}
+& \inf_{(\sigma_3, \sigma_4)} \{\exp [- m_0
(1-c)\Delta^2  (1+Q_1^-(r)\Delta )\sigma_3^2/3]+\exp [-m_0(1-c)\Delta^2(1-P_0\Delta)\sigma_4^2/2]\},
\end{align}
the infimum being taken in $\Sigma^-(r,\Delta,\xi)$, which is non empty.
\end{prop}
\noindent
The previous result already implies the second statement in Theorem \ref{principal} but, as in the excitatory case, we present a more explicit result, aimed to present bounds in terms of a single exponential function.  

For any good $r \geq 0$ and acceptable $\Delta$, 
define the weights

\begin{align}\label{A-Lambda-r}
\Lambda(\Delta, r)&=\sqrt {2(1-P_0\Delta)}+(1-\tilde r \psi\Delta )\sqrt{3(1+Q_1^-(r)\Delta)}
\\
\label{B-Lambda-r}
\Xi(\Lambda, r)&=\sqrt {2(1-P_1(r)\Delta)}+\sqrt{3(1+Q_0^-(r)\Delta)},
\end{align}
that define the $(\Delta, r)$-admissible threshold $\xi_-=\xi_-(\Delta,r)$ suggested for the time slot unit $\Delta$ and waiting parameter $r$ 
\begin{equation}\label{sigmaminus}
\xi_-:= \{\Lambda(\Delta,r)/(\Lambda(\Delta,r)+\Xi(\Delta,r))\}\cdot u^-(r)+\{\Xi(\Delta,r)/(\Lambda(\Delta,r)+\Xi(\Delta,r))\}\cdot l^-(\Delta,r).
\end{equation}

With the help of the auxiliary function
\begin{equation}\label{widthbis}
\zeta_-(\Delta,r):=(u^-(r)-l^-(\Delta,r))(\Lambda(\Delta, r)+\Xi(\Delta, r))
\end{equation}
the error rate achieved by $\xi_-(\Delta,r)$ is at least
\begin{equation}\label{rate-}
\rho_-(\Delta,r):=\Delta\tanh \left \{\ln \left(1+2/[\Delta^2 \zeta^{2}_-(\Delta,r)]\right)/4\right\}\left\{s \Delta \left (1-s \Delta/2\right) \zeta_-(\Delta,r)\right\}^2/(3+r),
\end{equation}
as precisely stated in the next result.

\begin{prop}\label{exestinh}
Let $r \geq 0$ be good, and $\Delta$ be an $r$-acceptable time slot unit. Then
 \\ $\bullet$ when the null hypothesis holds
\begin{equation}\label{only3}
\mathbb P_{\mathbf{u}_0} \big(In_T(\Delta,r) < \xi_-(\Delta,r))\leq 2 \exp\left \{-T \rho_-(\Delta,r)\right \};
\end{equation}
$\bullet$ when the inhibitory hypothesis holds
\begin{equation}\label{only4}
 \mathbb P_{\mathbf{u}_0} \big(In_T(\Delta,r) \geq \xi_-(\Delta,r))\leq 4 \exp\left \{-T \rho_-(\Delta,r)\right \}.
\end{equation}
\end{prop}
\noindent
Although display \eqref{rate+} shows that the rate $\rho_-(\Delta, r)$ as $\Delta \downarrow 0$ is of the order $\Delta^3$ for a fixed $r$, when values of $\Delta$ close to $0$ are not $r$-acceptable this has no practical value. At the contrary, since these values are acceptable when $\Delta_*^-(r)=0$, in this case it is fair to say that the rate is of a slower order than in the excitatory case, as expected.
\section{Conclusions}\label{sec:conclusions}
The idea of summarizing with a graph structure the dependence among the elements of a multivariate stochastic model has emerged as a key issue in 
several different applied probability contexts, from 
Markov random fields \cite{Lauritzen-1996} to time series analysis \cite{granger}. The common feature is that an edge connecting two nodes, representing two variables of the model, tells us something about the conditional probability of one of them given the other, together with a suitable \emph{environment}, i.e. configuration for the remaining nodes.
In this framework strategies for model choice have been proposed, based on estimators constructed for the desired conditional probabilities,
see \cite{Csiszar-Talata} and \cite{Bresler-Mossel-Sly} for Markov random fields, with the extension \cite{Bresler-Gamarkin-Shah} to the dynamic setting. For time series governed by point processes, the foundations for this approach were laid by the papers written by Brillinger and coauthors, see \cite{Brillinger-1975}, \cite{Brillinger1976}, \cite{Brillinger1988} and \cite{Brillinger-1988-b}. We mention also \cite{Eichler15graphicalmodeling}, specific for the class of multivariate Hawkes processes. Additional works on the subject, presenting both simulated and experimental data, are \cite{kobayashi2019reconstructing} and \cite{endo2021convolutional}.

The favourable feature of network of spiking neurons of Galves-Locherbach type in continuous time, is that it is possible to choose the environment in such a way that the conditional probabilities of interest depend just on the behaviour of the two neurons under investigation, at least up to a certain order in time. In a previous work on the subject \cite{EAGM}, this key observation made possible to construct ratio estimators based only on the recording of the spike trains of these two neurons, allowing to make inferences even on partially observed networks. This was a major improvement w.r.t. the papers by Duarte et al \cite{dglo} and by Ferreira et al  \cite{FERREIRA2025}, where nonparametric test statistics and likelihood techniques, respectively, were used for the detection of the synapses present in a discrete-time GL network. Differently from the discrete-time setting, in continuous time the choice of a suitably chosen time slot unit $\Delta$ is required for the choice of the conditioning events. A choice of $\Delta$ too small causes the estimates to be too noisy, but a too large $\Delta$ could hide the effect to be detected by seriously biasing the estimates. Therefore, in order to to ensure the consistency of the testing procedure, a compromise has to be found.

Ratio estimators for conditional probabilities count the occurrences of the events at the numerator and at the denominator in a window of observation of the network. It is convenient to count the number of occurrences of the event at the numerator for a fixed choice of the number of occurrences of the event at the denominator. When such a number is not reached, the experiment results in a failure. Since the events at the denominator become more rare as $\Delta$ shrinks, the required number of occurrences have to decrease with $\Delta$. Under suitable assumptions, a regime of counts guaranteeing the detectability of the synapses in the network, occurs up to events with (exponentially) small probability in the length $T$ of the window of observation of the network.  A particularly appealing choice for the detection thresholds is presented in the paper, where all the various probabilities of error are controlled by a single rate parameter.

The synaptic connections considered in the paper differs from the one examined in De Santis et al \cite{EAGM}, where both excitatory and inhibitory connections were felt instantaneously.
The reader is also addressed to De Santis~\cite{desantis2026synaptic}, where both a new estimator and a different conditioning strategy for the derivation of the probabilistic bounds are proposed in the setting of~\cite{EAGM}. The latter yields substantially sharper estimates even for the estimator already introduced in~\cite{EAGM} and, as a consequence, also enables a more effective multi-scale numerical scheme.

In the present paper only excitatory connections are assumed to have an immediate impact. On the contrary, the eventual inhibitory effects are built up over a large enough interval of time, making necesssary the selection of an additional waiting parameter $r$ in addition to the time slot unit. Sufficient (and necessary) conditions for the existence of an $r$ guaranteeing the detectability of inhibitory connactions have been given. While the results about testing excitatory connections are a natural improvement of those already appeared in De Santis et al~\cite{EAGM}, those concerning the test for inhibitory connections are entirely new.

\section*{Acknowledgments}
This work was supported by USP [{\em Mathematics, computation, language and the brain}], FAPESP [{\em Research, Innovation and Dissemination Center for Neuromathematics}, grant 2013/07699-0], CNPq [grant 309501/2011-3] and Sapienza [{\em Processi stocastici teoria e applicazioni} RM11615501013C24,  {\em Modelli stocastici nelle scienze e nell'in\-ge\-gne\-ria} RM11715C7D9F7762 
and {\em Dependent Point Processes: Neuronal Networks, Voting Theory, Ageing Properties}
 RP123188F3FCA243]. 
\bibliographystyle{plainurl}
\bibliography{Biblionew}
\appendix
\section{A relevant example}\label{sec:relevant}

In this appendix we present an example of network in which all the assumptions made throughout the paper are satisfied. Its main feature is the existence of a set $J$ of unobserved hidden neurons excited by the neurons in $I$, whose continuous activity results in turn in an inhibition of the neurons in $I$. More precisely, for any neuron $\ell \in J$ there is an associated \emph{discounted activity process}, defined for $0 \leq s \leq t$ by
$$
V^{\ell}(s,t) =  \sum_{k \in \mathcal{W}^{\ell}}v^{k \rightarrow \ell} \int_s^t e^{-b (t-r)} dN^k(r),
$$
where $b >0$ is a spontaneous \emph{leakage rate} common to all neurons in $J$, and $\mathcal{W}^{\ell}$ is the subset of neurons $k \in I$ that excite the hidden neuron $\ell \in J$ through a positive synaptic weight $v^{k \rightarrow \ell}>0$. For any neuron $i \in I$ the \emph{influence exerted on $i$ by the neurons in $J$} is defined as
$$
W^{i}(s,t):= \sum_{\ell \in J: i \in \mathcal {Z}^{\ell}} z^{\ell \rightarrow i} V^\ell(s,t)
$$
where $\mathcal {Z}^{\ell}$ is the subset of neurons $i \in I$ that are inhibited by the hidden neuron $\ell \in J$ through a positive synaptic weight $z^{\ell \rightarrow i}>0$. Setting
$$
\mathcal {V}_-^i:= \bigcup_{\ell \in J: i \in \mathcal {Z}^{\ell}} \mathcal {W}^{\ell}
$$
and 
$$
w^{k \rightarrow i}_-:= \sum_{\ell \in J: i \in \mathcal {Z}^{\ell},\, k \in \mathcal {W}^{\ell}} v^{k\rightarrow \ell}z^{\ell \rightarrow i},
$$
for $k \in \mathcal {V}_-^i$, we rewrite
$$
W^{i}(s,t)=\sum_{k\in \mathcal{V}_-^i} w^{k\rightarrow i}_- \int_s^t e^{-b (t-r)}dN^{k}(r).
$$
The membrane potential $U^i(t)$ is now defined as follows
\begin{equation}\label{totpotential}
U^i(t)=u_0^i(t)\mathbf 1_{\{t<T^i_1\}}+\sum_{k \in \mathcal {V}^i_+} w^{k \to i}_+\int_{L^i(t)}^t e^{-a_i(t-s)}dN^k(s)-\int_{L^i(t)}^t e^{-a_i(t-s)}W^i(L^i(t),s)ds,
\end{equation}
and since
$$
W^i(L^i(t),s)=\sum_{j \in \mathcal {V}^i_-}w^{k \to i}_{-}\int_{L^i(t)}^t e^{-b(s-r)}dN^k(r),
$$
the r.h.s. of \eqref{totpotential} becomes
$$
u_0^i(t)\mathbf 1_{\{t<T^i_1\}}+\sum_{k \in \mathcal {V}^i_+}w^{k\to i}_+\int_{L^i(t)}^t e^{-a_i(t-s)}dN^k(s)
$$
$$
-\sum_{k \in \mathcal {V}^i_-}w^{k\to i}_-\int_{L^i(t)}^t e^{-a_i(t-s)} \int_{L^i(t)}^s e^{-b(s-r)}dN^k(r)ds.
$$
Due to the equality 
$$
\int_{L^i(t)}^t e^{-a_i(t-s)} \int_{L^i(t)}^se^{-b(s-r)}dN^k(r) \cdot ds=
\int_{L^i(t)}^t e^{br-a_it} \int_r^t e^{s(a_i-b)}ds \cdot dN^k(r),
$$
the r.h.s. for $a_i=b$ is equal to
$$
\int_{L^i(t)}^t (t-r)e^{-a_i(t-r)}dN^k(r),
$$
otherwise it is equal to
$$
\int_{L^i(t)}^t (e^{-b(t-r)}-e^{-a_i(t-r)})/(a_i-b)\cdot dN^k(r).
$$
In this way an equation for $U^i$ of the form \eqref{def:u} is obtained, with $H^i(t)=e^{-a_it}$, and
\begin{equation}
K^i(t):=
\begin{cases}
te^{-a_it},\text{ if } a_i=b,
\\
(e^{-bt}-e^{-a_it})/(a_i-b),\text{ if } a_i \neq b.
\end{cases}
\end{equation}
Finally \textbf{Assumption \ref{H-i}} holds for suitable regularity assumptions on the $\phi^i$'s and suitable values of the parameters.
\vskip 6truemm

\section{Proofs.} \label{sec:proofs}
The proofs are based on a particular coupling of the counting measures $N^{i}$, and of the membrane potential processes $U^i$, $ i\in I$, in such a way that \eqref{def:u}  and \eqref{def:martingale}  hold. We consider  a  Poisson measure on $[0,\infty)\times [0,1]\times I$,
 $$
 \mathcal{N}(dt, dx,dz)= \sum_{k\geq 1} \delta_{(\mathcal{T}_k, X_k,Z_k)}(dt,dx,dz), 
 $$
 with intensity measure
 $$
 \mu_{\mathcal{N}}(dt\times dx\times \{i\})=dt\times dx,
 \quad \text{$i\in I$.}
 $$
 The times $ \mathcal{T}_k$, $ k\geq1$, are the jump times of a Poisson process of intensity $|I|$, hence we assume that $0<\mathcal{T}_1<\mathcal{T}_2<...$. 
Furthermore, the 
  marks $(X_k,Z_k)$, $k\geq 1$,  are independent and uniform in $[0, 1]\times I$.
 \\
 
 The  $\mathcal{T}_k$'s are  candidate spiking times for the neurons. For any $t$ in the initial interval $[0,\mathcal{T}_1)$   the counting process $\mathbf N(t)=(N^i(t)=N^i[0,t],\, i\in I)$, the vector of the last spiking times $\mathbf L(t)=(L^i(t), \, i \in I)$, and the potential vector  $\mathbf U(t)=(U^i(t), \, i \in I)$ are defined as
\begin{equation}\label{initio}
N^i(t)=0, \quad L^i(t)=0, \quad  U^i(t)=u^i_0(t),
\end{equation}
for $i \in I$. The jump time $\mathcal{T}_1$ is not accepted as a spike whenever
$$
Z_1=j, \quad X_1> \phi^j(U^j(\mathcal{T}_1-)),  
$$
in which case the prescription \eqref{initio} continues to hold for any $i\in I$ and for any $t \in [\mathcal{T}_1,\mathcal{T}_2)$.
\\
On the other hand, the jump time $\mathcal{T}_1$ is accepted as a spike  for neuron $j$ whenever
$$
Z_1=j, \quad X_1\leq \phi^j(U^j(\mathcal{T}_1-)),  
$$
in which case   $T^j_1=\mathcal{T}_1$. 
In this case, 
in the interval $[\mathcal{T}_1,\mathcal{T}_2)$, the processes $\mathbf N(t)$, $\mathbf L(t)$, and $\mathbf U(t)$ are updated as
\begin{align*}
N^j(t)&=1, \quad L^j(t)=\mathcal{T}_1, \quad U^j(t)=0,  
\\
N^i(t)&=0, \quad L^i(t)=0, \quad
U^i(t)=  u^i_0(t)+w^{j\to i}_+H^i_+(t-\mathcal{T}_1)-w^{j\to i}_-H^i_-(t-\mathcal{T}_1), \quad i\neq j.
\end{align*}
Observe that the condition $\mathcal{V}^i_+\cap \mathcal{V}^i_-=\emptyset$
 implies that at most one of the two last terms at the r.h.s. is present.

The construction is performed recursively in $k=1,2,\ldots$: the candidate time
 $\mathcal{T}_k$ is accepted as a spike for neuron $Z_k$ if and only if
$$
 \quad X_k\leq \phi^{Z_k}(U^{Z_k}(\mathcal{T}_k-)).  
$$

If $\mathcal{T}_k$ is not accepted as a spiking time then, for any $t \in [\mathcal{T}_{k},\mathcal{T}_{k+1})$ and $i\in I$, 
\begin{align*}
N^i(t)&=N^i(\mathcal{T}_k-)=N^i(\mathcal{T}_{k-1}),  \qquad
L^i(t)=L^i(\mathcal{T}_k-)=L^i(\mathcal{T}_{k-1}) 
\\
U^i(t)&= u^i_0(t) \, \mathbf{1}_{\{L^i(t)=0\}}+\sum_{j  \in \mathcal {V}^i_+} w^{j \to i}_{+}\int_{L^i(t)}^{\mathcal{T}_{k}}H^i_+(t-s) N^{j}(ds)
\\&{}\qquad 
-\sum_{j  \in \mathcal {V}^i_-} w^{j \to i}_{-}\int_{L^i(t)}^{\mathcal{T}_{k}}H^i_-(t-s) N^{j}(ds).
\end{align*}
Depending on the value of $L^i(t)$, the above formula coincides with  one of the two expressions implicit in \eqref{def:u}, taking also into account that, when $\mathcal{T}_k$ is not accepted,  there is no spike in the time interval $[\mathcal{T}_k,t)$.

If  $\mathcal{T}_k$ is  accepted  as a spiking time for neuron $Z_k$  then $\mathbf N(t)$, $\mathbf L(t)$ and $\mathbf U(t)$ are updated for $t \in [\mathcal{T}_k,\mathcal{T}_{k+1})$ according to

\begin{align*}
 N^{Z_k}(t)&=N^{Z_k}(\mathcal{T}_k-)+1,\quad L^{Z_k}(t)=\mathcal {T}_k, \quad U^{Z_k}(t)=0,
 \intertext{while, for $i\neq Z_k$}
  N^i(t)&=N^i(\mathcal{T}_k-)=N^i(\mathcal{T}_{k-1}), \quad \quad L^i(t)=L^i(\mathcal{T}_k-)=L^i(\mathcal{T}_{k-1}),
 \\
U^i(t)&=
u^i_0(t)\,\mathbf{1}_{\{L^i(t)=0\}} +w^{Z_{k}\to i}_+H^i_+(t-\mathcal{T}_{k})\mathbf 1_{\{Z_k \in \mathcal V^i_+\}}-w^{Z_{k}\to i}_-H^i_-(t-\mathcal{T}_{k})\mathbf 1_{\{Z_k \in \mathcal V^i_-\}}
 \\&{}\qquad\quad  +\sum_{j  \in \mathcal {V}^i_+} w^{j \to i}_{+}\int_{L^i(t)}^{\mathcal T_k-} H^i_+(t-s) N^{j}(ds)-\sum_{j  \in \mathcal {V}^i_-} w^{j \to i}_{-}\int_{L^i(t)}^{\mathcal T_k-} H^i_-(t-s) N^{j}(ds).\\
\end{align*}
\noindent

For the sequel we also need the following notation: for each neuron $i \in I$, and $x\in (0,\beta]$, we define the Poisson processes $N^{i,x}(t):= \mathcal{N}([0,t]\times [0,x]\times\{i\}),$ with intensity  $x$, and
$$
\overline{N}^i=N^{i,1}, \quad \underline{N}^i=N^{i,s},
$$
so that for any $i\in I$
$$
\underline{N}^{i}(t,t^\prime]\leq N^{i}(t,t^\prime]\leq \overline{N}^{i}(t,t^\prime], \quad 0\leq t<  t'.
$$
It is also convenient to use the notation
$$
N^{\mathcal {W}}(t,t^\prime]=\sum_{j \in \mathcal {W}}N^j(t,t^\prime],\quad  \quad 0\leq t< t', \quad \mathcal {W}\subset I,
$$
and the same notation for $\underline{N}$ and  $\overline{N}$.
\\ Finally, for a fixed interval $[a,b]\subset [0, \infty)$ and a function $h: [a,b] \rightarrow (0, 1] $ we define the non-homogeneous Poisson process on $[a,b]$ with intensity $h$
$$N^{i, h}(t)=\int_a^t\int_0^{h(u)} \mathcal{N}(du, dx,\{i\})$$.

With a few adjustments, the proof of Proposition~\ref{linearized} follows the steps indicated in \cite{EAGM}
First it requires two preliminary lemmas, for which the definition of the following sequences of "modified target events" is required: for $k=0,1,\ldots$ 
$$
\tilde A_{k}(\Delta)=A_{k}(\Delta)\cap\left\{N^{\mathcal {V}^1}\left(\theta_{k,0},\theta_{k+1,0}\right]=0\right\},
$$
$$
\tilde B_{k}(\Delta)=B_{k}(\Delta) \cap\left\{N^{\mathcal {V}^1}\left(\theta_{k,0},\theta_{k+1,0}\right]=0\right\},
$$
and for any $r \geq 0$
$$\tilde {C}_{r,k}(\Delta)= C_{r,k}(\Delta) \cap G_{r, k}(\Delta) \text{ and } \tilde {D}_{r,k}(\Delta)={D}_{r, k}(\Delta)\cap G_{r, k}(\Delta),
$$
where $G_{r, k}(\Delta)=\big\{Z_k^r=0\big\}$, with 
$$
Z_k^r:= N^{\mathcal V^1}(\theta_{k,0}^r, \theta_{k,1}^r]+N^{\{1\}\cup\mathcal V^1\setminus \{0\}}(\theta_{k,1}^r, \theta_{k,2}^r]+N^{\{1\}\cup\mathcal V^1}(\theta_{k,2}^r, \theta_{k,3}^r]+N^{\mathcal V^1}(\theta_{k,3}^r, \theta_{k+1,0}^r].
$$

Moreover, the following bound will be exploited
\begin{equation}\label{usedineq1}
1+x \leq \exp x,\quad x \in \mathbb R, \qquad \exp (-x)\leq 1-x+x^2/2=1-x(1-x/2), \quad 0<x<2,
\end{equation}
and, for $\beta \geq \alpha$,
\begin{equation}\label{usedineq2}
 [1-\exp (-  \beta x)] / [1-\exp (-  \alpha x)]\leq \beta/\alpha,\,\, x> 0,
\end{equation}
due to the fact that the function $x\mapsto \mathcal E_1(x)=(\exp x-1)/x$ is increasing in $\mathbb{R}^+$.  
\begin{lemma}\label{sopraesotto} Regardless of the initial membrane potential function $\mathbf {u_0}$, for $k=0,1,\ldots$, $\Delta>0$, and $r \geq 0$, 
the following inequalities hold
\begin{equation}\label{pBAtilde}
\mP_{\mathbf {u_0}}(\tilde B_k(\Delta)|\tilde A_k(\Delta) )
\left\{ 1- s^{-1}[1-\exp (-2d\Delta)]\right\}
\leq
\mP_{\mathbf {u_0}}(B_k(\Delta)|A_k(\Delta))
\end{equation}
\begin{equation}\label{pBAtildeadded}
\mP_{\mathbf {u_0}}(B_k(\Delta)|A_k(\Delta))
  \leq
\left\{1+s^{-3}[\exp (2ds\Delta)-1]\right\}
\mP_{\mathbf {u_0}}( \tilde B_k(\Delta)|\tilde A_k(\Delta))
\end{equation}

\begin{equation}\label{added}
 \mP_{\mathbf {u_0}}(\tilde {D}_{r,k}(\Delta)|\tilde {C}_{r,k}(\Delta) ) 
\leq
\left \{1- s^{-2}[1-\exp(-(3+r)d\Delta)]\right\}
\mP_{\mathbf {u_0}}({D}_{r,k}(\Delta)|{C}_{r,k}(\Delta) ) 
\end{equation}
\begin{equation}\label{pCDtilde}
\mP_{\mathbf {u_0}}({D}_{r,k}(\Delta)|{C}_{r,k}(\Delta) )  \leq
\left \{1+s^{-4}[\exp((3+r)ds\Delta)-1]\right\}
\mP_{\mathbf {u_0}}(\tilde {D}_{r,k}(\Delta)|\tilde {C}_{r,k}(\Delta) ) 
\end{equation}
\end{lemma}

\begin{proof} 
For any triple of events $E$, $F$ and $G$ with
$E\subset F$  the following immediate inequalities hold
$$
\mP (E\cap G|F\cap G)\, \left(1- \frac{\mP(F\setminus G)}{\mP(F)} \right) \leq \mP (E|F)
\leq
\left( 1+\frac{\mP (E\setminus G)}{\mP(E\cap G)} \right)\, \mP (E\cap G|F\cap G).
$$
Taking into account that   

\begin{align*}
A_k(\Delta)\setminus \tilde A_k(\Delta)&=\big\{N^1(\theta_{k,0}, \theta_{k,1}]>0, N^{\mathcal V_1}(\theta_{k,0}, \theta_{k+1,0}]>0 \big\},
\\
B_k(\Delta)\setminus \tilde B_k(\Delta)&=\big\{N^1(\theta_{k,0}, \theta_{k,1}] >0, N^1(\theta_{k,1}, \theta_{k+1,0}] >0, N^{\mathcal V_1}(\theta_{k,0}, \theta_{k+1,0}]>0 \big\}.
\end{align*}
\begin{align*}
{C}_{r,k}(\Delta)\setminus \tilde {C}_{r,k}(\Delta)
&= \big\{N^1(\theta_{k,0}^r, \theta_{k,1}^r] >0, N^0(\theta_{k,1}^r, \theta_{k,2}^r]>0, Z_k^r>0\big\}
\\
{D}_{r,k}(\Delta)\setminus \tilde{D}_{r,k}(\Delta)
&=\big\{ N^1(\theta_{k,0}^r, \theta_{k,1}^r] >0, N^0(\theta_{k,1}^r, \theta_{k,2}^r]>0, N^1(\theta_{k,3}^r, \theta_{k+1,0}^r]>0, Z_k^r>0\big\}
\end{align*}
the inequalities \eqref{pBAtilde} and \eqref{pBAtildeadded} are consequences of the bounds
$$
\frac{\mP_{\mathbf {u_0}}   ( A_k(\Delta)\setminus \tilde A_k(\Delta))   }{\mP_{\mathbf {u_0}}( A_k(\Delta))}
\leq \frac {\mP(\overline N^1(\theta_{k,0},\theta_{k,1}]>0)\mP(\overline N^{\mathcal V^1} (\theta_{k,0},\theta_{k+1,0}]>0)} {\mP(\underline N^1(\theta_{k,0},\theta_{k,1}]>0)}
$$
$$\leq (1- \exp (-\Delta)) (1-\exp (-2d\Delta))/ (1- \exp (-s\Delta))
\leq (1-\exp(-2d\Delta))/s,
$$
and
$$
\tfrac{\mP_{\mathbf {u_0}}   (B_k(\Delta)\setminus \tilde B_k(\Delta))}{\mP_{\mathbf {u_0}}(\tilde B_k(\Delta))}
\leq \frac {\mP(\overline N^1(\theta_{k,0},\theta_{k,1}]>0)\mP(\overline N^1(\theta_{k,1},\theta_{k+1,0}]>0)\mP(\overline N^{\mathcal V^1} (\theta_{k,0},\theta_{k+1,0}]>0)} {\mP(\underline N^1(\theta_{k,0},\theta_{k,1}]>0)\mP(\underline N^1(\theta_{k,1},\theta_{k+1,0}]>0)\mP(\underline N^{\mathcal V^1}(\theta_{k,0},\theta_{k+1,0}]=0)}
$$
$$
\leq \left[\frac {1- \exp (-\Delta)}
{1- \exp (- s\Delta) }   \right]^2 
\left[\frac {1-\exp (-2 d\Delta )}{\exp (-2ds\Delta)}\right]
=\left[\frac {1- \exp (-\Delta)}
{1- \exp (- s\Delta) }   \right]^2 
\left(\frac {1-\exp (-2 d \Delta) }{1-\exp (-2 ds \Delta)}\right)
$$
$$
\cdot [\exp (2 ds \Delta)-1]
\leq [\exp (2 ds \Delta)-1]/s^3.
$$
Moreover, setting
$$
\overline{Z}_k^r:= \overline{N}^{\mathcal V^1}(\theta_{k,0}^r, \theta_{k,1}^r]+\overline{N}^{\{1\}\cup\mathcal V^1\setminus \{0\}}(\theta_{k,1}^r, \theta_{k,2}^r]+\overline{N}^{\{1\}\cup\mathcal V^1}(\theta_{k,2}^r, \theta_{k,3}^r]+\overline{N}^{\mathcal V^1}(\theta_{k,3}^r, \theta_{k+1,0}^r],
$$
and
$$
\underline{Z}_k^r:= \underline{N}^{\mathcal V^1}(\theta_{k,0}^r, \theta_{k,1}^r]+\underline{N}^{\{1\}\cup\mathcal V^1\setminus \{0\}}(\theta_{k,1}^r, \theta_{k,2}^r]+\underline{N}^{\{1\}\cup\mathcal V^1}(\theta_{k,2}^r, \theta_{k,3}^r]+\underline{N}^{\mathcal V^1}(\theta_{k,3}^r, \theta_{k+1,0}^r],
$$
one has 
$$Z_k^r\leq \overline{Z}_k^r\leq \overline N^{\{1\}\cup \mathcal V^1} (\theta_{k,0}^r,\theta_{k+1,0}^r], \quad Z_k^r \geq \underline{Z}_k^r\geq \underline N^{\mathcal V^1} (\theta_{k,0}^r,\theta_{k+1,0}^r]
$$ 
implying
$$
\mP(Z_k^r>0)\leq \mP(\overline{Z}_k^r>0)\leq \mP(\overline N^{\{1\}\cup \mathcal V^1} (\theta_{k,0}^r,\theta_{k+1,0}^r]>0)\leq 1-e^{-(3+r)d \Delta },
$$
$$
\mP(Z_k^r=0)\geq \mP(\underline{Z}_k^r=0)\geq \mP(\underline N^{\{1\}\cup \mathcal V^1} (\theta_{k,0}^r,\theta_{k+1,0}^r]=0)\geq e^{-(3+r)d  \Delta }.
$$
The inequalities \eqref{added} and \eqref{pCDtilde} are consequences of the bounds
\begin{align*}
&\frac{\mP_{\mathbf {u_0}}   ({C}_{r,k}(\Delta)\setminus \tilde {C}_{r,k}(\Delta) ) }{\mP_{\mathbf {u_0}}( {C}_{r,k}(\Delta)) } \leq \frac {\mP(\overline N^1(\theta_{k,0}^r,\theta_{k,1}^r]>0)\mP(\overline N^0(\theta_{k,1}^r,\theta_{k,2}^r]>0)\mP(\overline{Z}_k^r>0)} {\mP(\underline N^1(\theta_{k,0}^r,\theta_{k,1}^r]>0)\mP(\underline N^0(\theta_{k,0}^r,\theta_{k,1}^r]>0)}\
\\
\leq &
\left[\frac{ 1-\exp (- \Delta) }{ 1-\exp (- s \Delta)}\right]^2
[1-\exp(-(3+r)d\Delta)]  
\leq [1-\exp (-(3+r)d  \Delta)]/s^2,
\end{align*}

\begin{align*}
&\frac{\mP_{\mathbf {u_0}}   ( {D}_{r,k}(\Delta)\setminus \tilde{D}_{r,k}(\Delta) )   }{\mP_{\mathbf {u_0}} (\tilde{D}_{r,k}(\Delta) ) } \leq
\\ 
& \frac {\mP(\overline N^1(\theta_{k,0}^r,\theta_{k,1}^r]>0)\mP(\overline N^0(\theta_{k,1}^r,\theta_{k,2}^r]>0)
 \mP(\overline N^{1} (\theta_{k,3}^r,\theta_{k+1,0}^r]>0)
 \mP(\overline{Z}_k^r>0)} {\mP(\underline N^1(\theta_{k,0}^r,\theta_{k,1}^r]>0)\mP(\underline N^1(\theta_{k,1}^r,\theta_{k,2}^r]>0)\mP(\underline N^0(\theta_{k,3}^r,\theta_{k+1,0}^r]>0)\mP(\underline{Z}_k^r=0)} \leq
\\
 & \Big[\frac{   1-\exp (- \Delta)    }{ 1-\exp (- s \Delta)}\Big]^3
\left[\frac {1-\exp (-(3+r)d \Delta)} {\exp (-(3+r)ds \Delta)}\right]=
\Big[\tfrac{   1-\exp (- \Delta )   }{ 1-\exp (- s \Delta )}\Big]^3
\left[\frac {1-\exp (-(3+r)d\Delta )} {1-\exp (-(3+r)ds\Delta) }\right]
\\
\cdot & (\exp ((3+r)ds  \Delta) -1)\leq  (\exp ((3+r)ds  \Delta)-1)/s^4.
 \end{align*}
\end{proof}

\begin{lemma}\label{stimasugiu}
Regardless of the initial membrane potential functions $\mathbf {u_0}$, for $k=0,1,\ldots$, for any $\Delta>0$ and $r \geq 0$, one has
	\begin{equation}\label{PBA}
	\exp (-(1-s)d\Delta)\leq
\frac {{ \mP_{\mathbf {u_0}} \big(  \tilde B_k(\Delta)|\tilde A_k(\Delta) \big)}}{ 1-\exp(- \phi^1 (0) \Delta)} \leq
\exp{(1-s)d\Delta}
	\end{equation}
and
\begin{equation}\label{PDC}
	\exp (-(1-s)d\Delta)\leq
\frac {{\mP_{\mathbf {u_0}} \big( \tilde D_{r,k}(\Delta)| \tilde C_{r,k}(\Delta) \big)}}{1-\exp (- \phi^1(0) \Delta)} \leq
\exp{(1-s)d\Delta},
	\end{equation}
provided the null hypothesis holds. If the excitatory hypothesis holds and $0<\Delta \leq T_{max}^+/2$
	\begin{equation}\label{PDC>}
 (1-\exp (- (\phi^1(0)+\tau )\Delta)\exp (-(1-s)d\Delta) \leq {\mP_{\mathbf {u_0}} \big(\tilde D_{0,k}(\Delta)|\tilde C_{0,k}(\Delta)  \big)},
	\end{equation}
whereas if the inhibitory hypothesis holds, for any $r\geq 0$ and $0<\Delta \leq T_{max}^-/(r+2)$
	\begin{equation}\label{PDC<}
  {\mP_{\mathbf {u_0}} \Big( \tilde D_{r,k}(\Delta)|\tilde C_{r,k}(\Delta)\Big)} \leq
(1-\exp (- (\phi^1 (0)   - \psi \tilde r\Delta )\Delta) \exp{(1-s)d\Delta}.	\end{equation}

\end{lemma}

\begin{proof}[Proof]  

For any $k=0,1,\ldots$, and $r \geq 0$ it is convenient to split the events $\tilde{A}_k(\Delta)$ and $\tilde{C}_{r,k}(\Delta)$ in the following way: 
$$\tilde{A}_k(\Delta)=\tilde A_{k-}(\Delta) \cap \tilde A_{k+}(\Delta), \quad \tilde{C}_{r,k}(\Delta)=\tilde C_{r,k-}(\Delta)\cap \tilde C_{r,k+}(\Delta),
$$
where
$$
\tilde A_{k-}(\Delta)=\big \{N^1\big(\theta_{k,0}, \theta_{k,1}\big]>0, N^{\mathcal {V}^1}\big(\theta_{k,0}, \theta_{k,1}\big]=0\big \},
\;
\tilde A_{k+}(\Delta)=\big \{ N^{\mathcal {V}^1}\big(\theta_{k,1}, \theta_{k+1,0}\big]=0\big \},
$$
\begin{align*}
\tilde C_{r,k-}(\Delta)&=\big \{N^1\big(\theta_{k,0}^r, \theta_{k,1}^r\big]>0,
N^0\big(\theta_{k,0}^r, \theta_{k,1}^r\big]>0, 
\\
&N^{\mathcal {V}^1}\big(\theta_{k,0}^r, \theta_{k,1}^r\big]=N^{\mathcal {V}^1 \cup\{1\} \setminus \{0\}}\big(\theta_{k,1}^r, \theta_{k,2}^r\big] =
N^{\mathcal V^1 \cup \{1\}}\big(\theta_{k,2}^r, \theta_{k,3}^r\big]=0\big \}
\\
& \tilde C_{r,k+}(\Delta)=\big\{N^{\mathcal {V}^1}\big(\theta_{k,3}^r, \theta_{k+1,0}^r\big]=0\big\}, \quad r\geq 0.
\end{align*}
Now, observe that for any triple of events $E$, $F_+$, $F_-$ and a $\sigma$-algebra $\mathcal{G}$, such that $F=F_+\cap F_-$ and $F_{-}$ is $\mathcal{G}$-measurable
\begin{equation}\label{midsigma}
\mathbb P(E|F)=\frac{ \mathbb P\left(E \cap F\right)}{\mathbb P \left(F\right)}= \frac{ \mathbb P\left(E \cap F_+ \cap F_-\right)}{\mathbb P \left(F_+ \cap F_-\right)}
= \frac{ \mathbb E\left(\mathbf{1}_{F_-} \mathbb{P}(E\cap F_+|\mathcal{G}) \right)}{ \mathbb E \left(\mathbf{1}_{F_-}\mathbb{P}( F_+|\mathcal{G}) \right)}.
\end{equation}
The relation \eqref{midsigma} is exploited for
$$
E=\big\{ N^{1}\big(\theta_{k,1}, \theta_{k+1,0}\big]>0\big\},
\;
F_-=\tilde A_{k-}(\Delta),\; F_+=\tilde A_{k+}(\Delta),\; \mathcal G= \mathcal F_{_{\theta_{k,1}}},
$$
in which case, with the notation $\mathbb{P}_{\mathbf{u}_0}^{t}(\cdot)= \mathbb{P}_{\mathbf{u}_0}(\cdot | \mathcal{F}_t)$
\begin{equation}\label{conditional1}
\mP_{\mathbf {u_0}} \big(  \tilde B_k(\Delta)| \tilde A_k(\Delta) \big) = \frac {\mathbb{E}_{\mathbf{u}}\big( \mathbf{1}_{\tilde A_{k-}(\Delta)}\mathbb P^{\theta_{k,1}}_{\mathbf{u}} \big(\{N^{1} (\theta_{k,1}, \theta_{k+1,0}]   >0\cap \tilde A_{k+}(\Delta)\big)}
{\mathbb{E}_{\mathbf{u}}\big( \mathbf{1}_{\tilde A_{k-}(\Delta)}\mathbb P^{\theta_{k,1}}_{\mathbf{u}} \big( \tilde A_{k+}(\Delta)\big)\big)}.
\end{equation}

Next we proceed to bound the r.h.s.\@ in \eqref{conditional1}. Observe that on the event $\tilde A_{k-}(\Delta)$ one has $U^1(\theta_{k,1})=0$. And when this condition is realized
$$
\{N^{1, \phi^1(0)} (\theta_{k,1}, \theta_{k+1,0}] >0,\overline {N}^{\mathcal {V}^1}(\theta_{k,1}, \theta_{k+1,0}]=0\}
\subset \{N^{1} (\theta_{k,1}, \theta_{k+1,0}] >0 \}\cap \tilde A_{k+}(\Delta) 
$$
\begin{equation}\label{keyineq}
\subset \{N^{1, \phi^1(0)} (\theta_{k,1}, \theta_{k+1,0}] >0,\underline {N}^{\mathcal {V}^1}(\theta_{k,1}, \theta_{k+1,0}]=0\}
\end{equation}
from which on the event $\tilde A_{k-}(\Delta)$
$$
\exp (-d_1  \Delta)\leq \frac
{\mathbb P^{\theta_{k,1}}_{\mathbf{u}} \big(N^{1}(\theta_{k,1}, \theta_{k+1,0}] >0,\tilde A_{k+}(\Delta)\big)}{1-\exp (-\phi^1(0)\Delta)}\leq
\exp (-d_1 s \Delta),
$$
where $d_1=|\mathcal{V}^1|+1$, and likewise
$$
\exp (-d_1 \Delta)\leq \mathbb P^{\theta_{k,1}}_{\mathbf{u}} \big(\tilde A_{k+}(\Delta)\big)
\leq \exp (-d_1 s \Delta).
$$
Inserting in \eqref{conditional1} and taking into account that $d_1 \leq d$, \eqref{PBA} is readily obtained.

Next we exploit \eqref{midsigma} for
$$
E=\{N^{1} (\theta_{k,3}^r, \theta_{k+1,0}^r] >0\},\;
F_-=\tilde C_{r,k-}(\Delta), \; F_+=\tilde C_{r,k+}(\Delta), \; \mathcal G=
\mathcal F_{\theta_{k,3}^r},
$$
in which case
\begin{equation}\label{conditional2}
\mP_{\mathbf {u_0}}(\tilde {D}_{r,k}(\Delta)|\tilde {C}_{r,k}(\Delta) ) =\frac {\mathbb{E}_{\mathbf{u}}\big( \mathbf{1}_{\tilde C_{r,k-}(\Delta)}\mathbb P^{\theta_{k,3}^r}_{\mathbf{u}} (\{N^{1} (\theta_{k,3}^r,  \theta_{k+1,0}^r] >0\}\cap
\tilde C_{r,k+}(\Delta)\big)\big)} 
{\mathbb{E}_{\mathbf{u}}\big( \mathbf{1}_{\tilde C_{r,k-}(\Delta)}\mathbb P^{\theta_{k,3}^r}_{\mathbf{u}} \big(\tilde C_{r,k+}(\Delta)\big)\big)}.
\end{equation}
\noindent
In order to bound the r.h.s.\@ in \eqref{conditional2}, 
we have to distinguish the three cases:  
\\
$\bullet$ The null hypothesis holds.
\\ 
This case is dealt with in the same way as just done for \eqref{conditional1},  leading to \eqref{PDC}.
\\
$\bullet$ The excitatory hypothesis holds. \\
For this case observe that, on the event $\tilde C_{0,k-}(\Delta)$,  with $2\Delta \leq T^+_{max}$, one  necessarily has $\phi^1(U^1(t))\geq \phi^1(0)+\tau$, for $t> \theta_{k,2}^0=\theta_{k,3}^0$, up to the first spiking time occurring after this instant of time. Thus, on the event $\tilde C_{0,k-}(\Delta)$ one has
$$
\{N^{1, \phi^1(0)+\tau} (\theta_{k,3}^0, \theta_{k+1,0}^0] >0,\overline {N}^{\mathcal {V}^1} (\theta_{k,3}^0, \theta_{k+1,0}^0] =0\}\subset \{N^{1}  (\theta_{k,3}^0, \theta_{k+1,0}^0]  >0\} \cap \tilde C_{0,k+}(\Delta) 
$$
\begin{equation}\label{keyineq2}
 [1-\exp (-(\phi^1(0)+\tau)\Delta)]\exp (-d_1 \Delta) \leq \mathbb P^{\theta_{k,3}^0}_{\mathbf{u}} \big(\tilde D_{0,k}(\Delta)\cap \tilde C_{0,k+}(\Delta)\big) 
\end{equation}
and likewise, taking into account that
$$
\tilde C_{0,k+}(\Delta) \subset \{\underline N^{\mathcal V^1}(\theta_{k,3}^0, \theta_{k+1,0}^0]=0\}
$$
one has
\begin{equation}{\label{keyneq22}}
\mathbb P^{\theta_{k,3}^0}_{\mathbf{u}} \big(\tilde C_{0,k+}(\Delta)\big) \leq \exp (-d_1 s \Delta).
\end{equation}
The bounds \eqref{keyineq2} and \eqref{keyneq22} are enough to establish \eqref{PDC>}. 
\\
$\bullet$ The inhibitory hypothesis holds. 

For this case observe that, as a consequence of \textbf{Assumption \ref{H-i}}, on the event $\tilde C_{r,k-}(\Delta)$, with $(2+r) \Delta \leq T^-_{max}$, one has 
\begin{equation}\label{keyineq3}
\{N^{1} (\theta_{k,3}^r, \theta_{k+1,0}^r]  >0\} \cap \tilde C_{r,k+} (\Delta)
\subset \{N^{1, h } (\theta_{k,3}^r, \theta_{k+1,0}^r] >0,\underline {N}^{\mathcal {V}^1}(\theta_{k,3}^r, \theta_{k+1,0}^r] =0\}
\end{equation} 
since
$$
\phi^1(U^1(t))\geq h(t):=\phi^1(0)-\psi \big(t-\theta_{k,2}^r\big), \quad t \in \big(\theta_{k,3}^r,  \theta_{k+1,0}^r\big].
$$
This implies that, on the event $\tilde C_{r,k-}(\Delta)$, with $(2+r) \Delta \leq T^-_{max}$, one has
$$
 \mathbb P^{\theta_{k,3}^r}_{\mathbf{u}} \big(\tilde D_{r,k}(\Delta)\cap \tilde C_{r,k+}(\Delta)\big) \leq \left(1-\exp \left \{-\int_{\theta_{k,3}^r}^{\theta_{k+1,0}^r}h(t)dt\right \}\right)\exp (-d_1 s \Delta).
$$
Taking into account that
$$
\int_{\theta_{k,3}^r}^{\theta_{k+1,0}^r}h(t)dt=\Delta \int_{0}^{1}\left \{\phi^1(0)-\psi (r+u)\Delta \right \}du=\Delta \left\{\phi^1(0)-\psi \tilde r\Delta\right\}
$$
one gets 
\begin{equation}\label{rplushalf}
\mathbb  P^{\theta_{k,3}^r}_{\mathbf{u}} \big(\tilde D_{r,k}(\Delta)\cap \tilde C_{r,k+}(\Delta)\big) \leq \Big\{1-\exp [-\Delta \big(\phi^1(0)-\psi \tilde r \Delta \big)]\Big\}\exp (-d_1 s \Delta).
\end{equation}

\noindent
Likewise, taking into account that
$$
\{\overline N^{\mathcal V^1}(\theta_{k,3}^r,\theta_{k+1,0}^r]\} \subset \tilde C_{r,k+}(\Delta)
$$
one has
$$
e^{-d_1 \Delta} \leq \mathbb P^{\theta_{k,3}^r}_{\mathbf{u}} \big(\tilde C_{r,k+}(\Delta)\big),
$$
which, together with \eqref{rplushalf}, allows to establish \eqref{PDC<}. 

 \end{proof}  
From the previous two lemmas it follows that, for any $\Delta>0$ and $k=0,1,2,\ldots$

\begin{equation}\label{lower-PBA1}
	\exp (-(1-s)ds\Delta)\left\{ 1-[1-\exp (-2d\Delta )]/s\right\}\leq
\frac {\mP_{\mathbf {u_0}} \big( {B_k(\Delta)}|A_k(\Delta)\big)}{ 1-\exp  (- \phi^1 (0) \Delta)}
	\end{equation}
	\begin{equation}\label{upper-PBA1}
\frac {\mP_{\mathbf {u_0}} \big( {B_k(\Delta)}|A_k(\Delta)\big)}{ 1-\exp  (- \phi^1 (0) \Delta)} \leq
\exp (-(1-s)ds\Delta)\left\{ 1+[\exp (2 ds \Delta)-1]/s^3\right\}
	\end{equation}

Furthermore, setting
$$
\epsilon_+=
\begin{cases}
0 & \text{if null hypothesis holds} 
\\
1 & \text{if excitatory hypothesis holds}
\end{cases}
\quad
\epsilon_-=
\begin{cases}
0 & \text{if null hypothesis holds}
\\
1 & \text{if inhibitory hypothesis holds}
\end{cases}
$$
we write in a compact way that, for $r \geq 0$
\begin{equation}\label{PDC>bis}
	\exp (-(1-s)d\Delta) \{1- [1-\exp (-(3+r(1-\epsilon_+))d\Delta)]/s^{2}\}\leq
\frac {\mP_{\mathbf {u_0}} \big( D_{(1-\epsilon_+)r,k}(\Delta)|C_{(1-\epsilon_+)r,k}(\Delta)\big)}{ 1-\exp (- (\phi^1(0)+\epsilon_+ \tau) \Delta)}
\end{equation}
holds for $\epsilon_+=0$, for any $\Delta>0$, and for $\epsilon_+ =1$, for any $0<\Delta T^+_{max}/2$; 
in addition
	\begin{equation}\label{PDC<bis}
\frac {\mP_{\mathbf {u_0}} \big( {D_{\epsilon_-r, k}(\Delta)}|C_{\epsilon_-r, k}(\Delta)\big)}{1-\exp (- (\phi^1 (0)   - \epsilon_- \psi\tilde r \Delta )\Delta)} \leq
\exp ((1-s)d\Delta)\left\{1+[\exp ((3+\epsilon_-r) ds  \Delta)-1]/{s^4}\right\},	\end{equation}
holds for $\epsilon_-=0$, for any $\Delta>0$, and for $\epsilon_-=1$, for any $0<\Delta \leq T^-_{max}/(r+2)$. Next, we can proceed with the

\begin{proof}[Proof of Proposition~\ref{linearized}]
Let us start with the lower bounds. To this aim each factor in the lower bounds of inequalities \eqref{lower-PBA1} and \eqref{PDC>bis} will be considered separately. Since $(\phi(0)+\epsilon_+ \tau) \leq 1$
it follows that
\begin{equation} 
\begin{split}
0<\big(\phi^1(0)+\epsilon_+ \tau\big) \Delta \left(1- \Delta/2\right)  \leq
 \big(\phi^1(0)+\epsilon_+ \tau\big) \Delta& \left(1- (\phi^1(0)+\epsilon_+ \tau)\Delta /2\right)
 \\ & <  1-\exp (- (\phi^1(0)+\epsilon_+ \tau)\Delta)
 \end{split}\label{sbs4}
\end{equation}
as long as $\Delta <2$. On the other hand the following lower bounds hold
\begin{equation}\label{sbs}
\begin{split}
1-(1-s) d\Delta &\leq \exp{(-(1-s)d\Delta)}, \qquad 
1-2d\Delta/s \leq  1- [1-\exp{(-2d\Delta) }]/s,
\\
1- {\big(3+r\big) d\Delta/s^2} &\leq 1- [1-\exp{(-(3+r)d\Delta) }]/s^2, \quad r \geq 0.
\end{split}
\end{equation}
Notice that all the l.h.s.\@ in \eqref{sbs} are  positive under the assumptions $0<\Delta<\Delta^+$
(for $\epsilon_+=1$), and $0<\Delta<\Delta^-(r)$
(for $\epsilon_+=0$), with $r \geq 0$. 

Therefore, by multiplying the lower bounds in
\eqref{sbs4} and  \eqref{sbs}  
side by side, provided they are positive, one gets 
$$
\left(1-\Big[2d/s+d(1-s)+1/2\Big] \Delta\right) \phi^1(0)\Delta=\left(1-P_0\Delta\right)\phi^1(0)\Delta\leq { \mP_{\mathbf {u_0}} ( {B_k(\Delta)}|A_k(\Delta))}, 
$$
where $P_0$ has been defined in \eqref{pii}, and

\begin{align*}
 &\ \left(1-\Big[s^{-2}d [3+(1-\epsilon_+) r]+d(1-s)+1/2\Big]\Delta \right) \big(\phi^1(0)+\epsilon_+ \delta\big) \Delta
\\&= \left(1- P_1((1-\epsilon_+)r) \Delta \right)\big(\phi(0)+\epsilon_+ \delta\big) \Delta \leq { \mP_{\mathbf {u}} ( {D_{(1-\epsilon_+)r,k}(\Delta)}|C_{(1-\epsilon_+)r,k}(\Delta))},
\end{align*}
where $P_1(r)$ has been defined in \eqref{Delta-b-r}. Since $P_0<P_1(r)$ for any $r \geq 0$, the condition $0<\Delta<{P_1^{-1}(r)}$ guarantees the positivity of the l.h.s.\@ in both the two displays above, and the last inequality is obviously guaranteed either by $0<\Delta <\Delta^+$, or by $0<\Delta< \Delta^-(r)$, for $r \geq 0$, corresponding to $\epsilon_+=1$ and $\epsilon_+=0$, respectively.

Once the above lower bounds are settled, we turn our attention to the upper bounds. 
We first consider the factors in \eqref{upper-PBA1} and \eqref{PDC<bis} not involving $\phi^1(0)$, getting
$$
\exp {((1-s)d\Delta)}\left(1+[\exp {(2sd\Delta) }-1]/s^3\right)
$$
$$
\leq \left(\exp {((1+s)d\Delta)}-(1-s^3)\exp {((1-s)d\Delta)} \right)/s^3
$$
\begin{equation}\label{ineq-1}
\leq \left(\exp {((1+s)d\Delta)}-(1-s^3)(1+(1-s)d\Delta )\right)/s^3
\end{equation}
and 
$$
\exp ((1-s)d\Delta)\left(1+ [\exp ((3+\epsilon_-r) sd \Delta)-1]/s^4\right)
$$
$$
\leq \left( \exp ((1+2s+\epsilon_-rs)d\Delta)-(1-s^{4})\exp ((1-s)d\Delta)\right)/s^4
$$
\begin{equation}\label{ineq-2}
\leq \left(\exp ((1+2s+\epsilon_-rs)d\Delta)-(1-s^{4})(1+(1-s) d \Delta)\right)/s^4.
\end{equation}

\noindent
In order to bound the exponential term at the r.h.s.\@ of \eqref{ineq-1} observe that either for $0<\Delta \leq \Delta^{+}$ or $0<\Delta<\Delta^-(r)$, with $r \geq 0$, due to the increasing property of $\mathcal E_{1}$, 
$$
\exp ((1+s) d\Delta) 
\leq 1+(1+s)d\Delta  \mathcal{E}_{1}((1+s)d\Delta^{+}),
$$
$$
 \exp  ((1+s)d\Delta) 
\leq 1+(1+s) d\Delta \mathcal{E}_{1}((1+s)d\Delta^{-}(r)).
$$

Plugging these upper bounds in \eqref{ineq-1}, we get
$$
\exp ((1-s)d\Delta)\left(1+[\exp(2sd  \Delta)-1]/s^3\right)
\leq 1+Q_0^{\pm}(r) \Delta,
$$
where $Q_0^{\pm}(r)$ has been defined in \eqref{cuzero}. Likewise to bound the exponential term at the r.h.s.\@ of \eqref{ineq-2}, observe that  either for $0<\Delta \leq \Delta^{+}$ ($\epsilon_-=0$) or $0<\Delta<\Delta^-(r)$, with $r \geq 0$ ($\epsilon_-=1$),  
\begin{align*}
\exp ((1+2s)d\Delta) 
&\leq 1+(1+2s)d\Delta \mathcal{E}_{1}\left( (1+2s)d\Delta^{+}\right), 
\\
\exp ((1+2s+rs)d\Delta) &\leq 1+(1+2s+rs)d\Delta \mathcal{E}_{1}\left( (1+2s+rs)d\Delta^{-}(r)\right),
\end{align*}
respectively. Plugging these upper bounds in \eqref{ineq-2}, we get
\begin{equation}
\exp ((1-s)d\Delta)\left(1+ [\exp ((3+\epsilon_-r)d\Delta )-1]/s^4\right)\leq 1+Q_1^{\pm}(\epsilon_-r),
\end{equation}
where $Q_1^{\pm}(r)$ has been defined in \eqref{cuuno}.
The bounds are completed by taking into account that 
$$
1-\exp (- \left(\phi^1 (0)   - \epsilon_-\tilde r\psi\Delta \right)\Delta) \leq \Big(\phi^1 (0)   - \epsilon_-\tilde r\psi\Delta \Big)\Delta,
$$
either for $0<\Delta \leq \Delta^{+}$ ($\epsilon_-=0$) or $0<\Delta<\Delta^-(r)$, with $r \geq 0$ ($\epsilon_-=1$).
\end{proof}

\begin{proof}[Proof of Corollary \ref{differences}] 
In order to get the bound \eqref{normal2}, subtract the r.h.s.\@ of \eqref{INEQ-PBA-lower} from the l.h.s.\@ of \eqref{INEQ-L3-PDC-lower-inV+-lower}, and observe that $\phi^1(0)\leq 1-\tau$. For the remaining bounds recall that $\phi^1(0)\leq 1$ and: 
\\$(i)$ for the bound \eqref{normal0}, subtract the l.h.s.\@ of \eqref{INEQ-PBA-lower} from the r.h.s.\@ of \eqref{PDC-upper-noint};
\\$(ii)$ 
for the bound \eqref{normal3}, subtract the l.h.s.\@ of \eqref{INEQ-PBA-upper-in} from the r.h.s.\@ of \eqref{INEQ-L3-PDC-upper-inV-};
\\$(iii)$ for the bound \eqref{normal1}, subtract the r.h.s. of \eqref{INEQ-PBA-upper-in} from the l.h.s. of \eqref{PDC-lower-noint}.
\end{proof} 

\begin{proof}[Proof of Proposition \ref{new}] 
 From \eqref{Delta-b-r} and \eqref{inhibit} $r$ is good if it satisfies the following two inequalities
\begin{equation}\label{primero}
\frac {P_0+P_1(r)+Q_0^-(r)+Q_1^-(r)-\tilde r\psi}{\tilde r\psi Q_1^-(r)} < 1/P_1(r)
\end{equation}
and
\begin{equation}\label{segundo}
\frac {P_0+P_1(r)+Q_0^-(r)+Q_1^-(r)-\tilde r\psi}{\tilde r\psi Q_1^-(r)} < T^-_{max}/(r+2).
\end{equation}
With straightforward manipulations \eqref{primero} is rewritten as
\begin{equation}\label{manipu}
P_1(r)\big(P_0+Q_0^-(r)\big)<[\tilde r\psi-P_1(r)]\big(P_1(r)+Q_1^-(r)\big),
\end{equation}
which implies that \begin{equation}\label{necesse0}
\tilde r\psi > P_1(r)=d(r+3)/s^2+d(1-s)+1/2,
\end{equation}

equivalently
\begin{equation}\label{necesse}
r\left(\psi-d/s^2\right) >3d/s^2+d(1-s)+ (1-\psi)/2.
\end{equation}
The latter has a solution $r\geq 0$ if and only if $\psi>d/s^2$. In fact either the r.h.s. of \eqref{necesse} is non-positive, that means 
$$
\psi \geq 6d/s^2+1+2d(1-s)>d/s^2, 
$$
guaranteeing that any $r\geq 0$ is a solution of \eqref{necesse}, or the r.h.s. of \eqref{necesse} is positive and it is clear that $\psi > d/s^2$ is required to have a positive solution to \eqref{necesse}. Next assume that $\psi > d/s^2$. 
Recalling the expressions \eqref{pii}, \eqref{Delta-b-r}, \eqref{cuzero} and \eqref{cuuno}, one gets
$$
\lim_{r \to +\infty} P_0/r=\lim_{r \to +\infty} Q_0^-(r)/r=0, \quad  \lim_{r \to +\infty} P_1(r)/r=d/s^2, 
$$
$$
\lim_{r \to +\infty} Q_1^-(r)/r=d\mathcal E_1(s(s^2 \wedge T^-_{max}))/s^3=d\mathcal E_1(sT^-_{max})/s^3,  
$$
the last equality being due to the fact that $d/s^2<\psi \leq (1-s)/T^-_{max}$ implies 
$$T^-_{max}<dT^-_{max}\leq s^2(1-s)<s^2.$$ By dividing both sides of \eqref{manipu} by $r^2$ and sending $r$ to $+\infty$, the l.h.s.\@ of \eqref{manipu} tends to zero, whereas the r.h.s.\@ tends to a positive number, so \eqref{manipu} is always satisfied for $r$ large enough. On the other hand, by rewriting \eqref{segundo} as
$$
(r+2)\left(P_0+P_1(r)+Q_0^-(r)+Q_1^-(r)\right)<\big(r+\tfrac{1}{2}\big)\psi\left(r+2+T^-_{max}Q_1^-(r)\right)
$$
and dividing both sides by $r^2$ and sending $r$ to $+\infty$, one obtains the limit inequality 
$$
 s-{s^3}\psi/d \leq \mathcal E_1(sT^-_{max})(\psi T^-_{max}-1),
$$
Thus
\begin{equation}\label{limineq}
\psi > \frac{\mathcal E_1(sT^-_{max})+s}{T^-_{max}\mathcal E_1(sT^-_{max})+s^3/d},
\end{equation}
is sufficient to ensure \eqref{segundo} for $r$ large enough. Finally observe that being $dT_{max}^- < s^2$, it follows
$$\frac{\mathcal E_1(sT^-_{max})+s}{T^-_{max}\mathcal E_1(sT^-_{max})+s^3/d} >{d}/{s^2}$$
and the second statement of the proposition is proved.

The third statement is immediately obtained, since the limit as $T^-_{max} \to + \infty$ of the left endpoint of the interval \eqref{limineq-statement} is finite and the right one is $+\infty$. Finally, to prove the last statement, observe that $\Lambda^-_*(r)=0$ means
$$
(r +\tfrac {1}{2})\psi > P_0+P_1(r)+Q_0^-(r)+Q_1^-(r).
$$
which for $\psi$ large is guaranteed uniformly in $r \geq 0$. Indeed the function at the r.h.s. can be bounded from above by a function affine in $r$, with a slope
decreasing as $T^-_{max}$ decreases to zero. Indeed this must necessarily happen as $\psi$ grows to infinity, in order to fulfil \eqref{twothreebound}.

\end{proof}

The proofs of Proposition \ref{necset} and \ref{fail} are based on the following result, which is well-known in the i.i.d.\@ case \cite{hagerup}. 

\begin{lemma}[Corollary 1 in  \cite{EAGM}]\label{domination}
Let $Y_1,\ldots,Y_n$ be Bernoulli random variables with the property
\begin{equation}\label{caso-c}
\mathbb P(Y_{k+1}=1|Y_1,...,Y_k)\geq \rho,\,\,\, k=0,\ldots,n-1,
\end{equation}
for some constant $\rho>0$. Then for any $0<\gamma<1$
\begin{equation}\label{Tesicaso-c}
\mathbb P(Y_1+\ldots+Y_n\leq n\rho(1-\gamma)) \leq \exp (-n\rho \gamma^2/2).
\end{equation}

\noindent
Likewise, when $Y_1,\ldots,Y_n$ have the property
\begin{equation}\label{caso-C}
\mathbb P(Y_{k+1}=1|Y_1,...,Y_k)\leq \rho,\,\,\, k=0,\ldots,n-1,
\end{equation}
for some constant $\rho<1$, then for any $0<\gamma<1$
\begin{equation}\label{Tesicaso-C}
\mathbb P(Y_1+\ldots+Y_n\geq n\rho (1+\gamma)) \leq \exp (-n\rho \gamma^2/3).
\end{equation}
\end{lemma}

\begin{proof}[Proof of Proposition \ref{necset}] It is enough to observe that the assumptions in Lemma \ref{domination} are fulfilled by the random variables $\mathbf 1_{B_{\iota_{\ell}}(\Delta)}$, conditional to the occurrence of the events $A_{\iota_{\ell}(\Delta)}$, $\ell=1,\ldots,m$, where $\iota_{\ell}$ indicates the index of the $\ell$-th occurrence (in $k$) of $A_k(\Delta)$. The same holds true for
the random variables $\mathbf 1_{D_{r,\kappa_{\ell}(\Delta)}}$,  conditional to the occurrence of the events $C_{r,\kappa_{\ell}(\Delta)}$, for $\ell=1,\ldots,m$, where $\kappa_{\ell}$ indicates the $\ell$-th occurrence (in $k$) of $C_{r,k}(\Delta)$.
Finally the bounds in Proposition \ref{linearized} are used, taking into account that $s \leq \phi(0)$ and $m \leq \lceil m \rceil$. 
\end{proof}
\begin{proof}[Proof of Proposition \ref{fail}] It proceeds along the same lines as the proof of the previous proposition, starting from the second inequality in \eqref{usedineq1} to obtain
$$
1-\exp (-x) \geq x (1-x/2),
$$
(notice that for $x<1$ the function at the r.h.s. is increasing in $x$), which is used to get the lower bounds $s \Delta (1-s\Delta/2)$ and 
$s^2 \Delta^2 (1-s\Delta/2)^2$ for the probability that
$\mathbf 1_{A_k(\Delta)}=1$ and $\mathbf 1_{C_{r,k(\Delta)}}=1$, respectively, for $k=0,1,\ldots, n-1$.  
\end{proof}
\begin{proof}[Proof of  Proposition \ref{excite}] First of all, being $\Delta$-admissible, $\xi$ is positive. Next observe that, by the definition \eqref{extest} of $Ex_T(\Delta)$, setting $m=m_0(T,\Delta,0)(1-c)$, when the null hypothesis holds 
    \begin{equation}\label{crossing1}
\mathbb P_{\mathbf{u}_0} \big(Ex_T(\Delta) > \xi \big)\leq
\mathbb P_{\mathbf u_0}\big(R^{D|C}_{m}(\Delta, 0)-R^{B|A}_{m}(\Delta) \geq \xi \Delta\big),
    \end{equation}
    and, when the excitatory hypothesis holds
    \begin{align}\notag 
\mathbb P_{\mathbf{u}_0} \big(Ex_T(\Delta) \leq \xi\big)
&\leq \mathbb P_{\mathbf{u}_0}\big(F_T(\Delta, 0)\big)
\\&+P_{\mathbf u_0}\big(R^{D|C}_{m}(\Delta, 0)-R^{B|A}_{m}(\Delta) \leq \xi \Delta \big).\label{crossing2}
\end{align}
Again, observe that if the null hypothesis holds, whenever
$$
R^{D|C}_{m}(\Delta,0)<\phi^1(0) \Delta (1+Q_1^+\Delta)(1+\gamma_1)
$$
and
$$
R^{B|A}_{m}(\Delta) >\phi^1(0)  \Delta (1-P_0\Delta)(1-\gamma_2),
$$
we obtain, for any choice of $\gamma_h \in (0,1)$ for $h=1,2$, taking into account that $\phi^1(0)< 1$,
\begin{align*}
&R^{D|C}_{m}(\Delta,0)-R^{B|A}_{m}(\Delta) 
\\<& \phi^1(0)\Delta\Big\{\big(Q_1^++P_0\big)\Delta
+\gamma_1\big(1+Q_1^+\Delta\big)+\gamma_2\big(1-P_0\Delta\big) \Big\} 
\\
<& \Delta\Big\{\big(Q_1^++P_0\big)\Delta +\gamma_1\big(1+Q_1^+\Delta\big)+\gamma_2\big(1-P_0\Delta\big)\Big\}= \xi \Delta,
\end{align*}
once $(\gamma_1,\gamma_2) \in \Gamma^0(\Delta, \xi)$. Thus the probability that $0$ is falsely detected as an excitatory neighbor of $1$ does not exceed the sum of the r.h.s.\@ of~\eqref{lowerboundfree} and~\eqref{upperboundex}, from which, exploiting the union bound, the r.h.s.\@ of~\eqref{Errest1} is obtained. Notice that the $\Gamma^0(\Delta, \xi)$ is non empty, due to the fact that 
the r.h.s.\@ of~\eqref{firstlineq} does not exceed the length of the $\Delta$-admissible interval
\begin{equation}\label{short}
\tau - \big(P_1(0)+(1-\tau)Q_0^+(0)+P_0+Q_1^+(0)\big) \Delta 
< 2+\big(Q_1^+(0)-P_0\big)\Delta,
\end{equation}
the r.h.s. being equal to the expression at the l.h.s. of ~\eqref{firstlineq}, when $\gamma_1=\gamma_2=1$. 

Likewise, observe that when the excitatory hypothesis holds, whenever 
$$
R^{D|C}_{m}(\Delta,0)>(\phi^1(0)+\tau) \Delta \big(1-P_1(0)\Delta\big)(1-\gamma_3),
$$
and
$$
R^{B|A}_{m}(\Delta) <\phi^1(0)  \Delta \big(1+Q_0^+(0)\Delta\big)(1+\gamma_4),
$$
we obtain, thanks to $\phi^1(0)\leq 1-\tau$,
\begin{align*}
&R^{D|C}_{m}(\Delta,0)-R^{B|A}_{m}(\Delta)
\;
>\;
\tau \Delta\big(1-P_1(0) \Delta\big)(1-\gamma_3)
\\
-&(1-\tau)\Delta \Big\{\big(P_1(0)+Q_0^+(0)\big)\Delta+\gamma_3\big(1-P_1(0)\Delta\big)+\gamma_4\Big(1+Q_0^+(0) \Delta\big)\Big\}
\\=&\Big\{\tau-\big(P_1(0)+(1-\tau)Q_0^+(0)\big)\Delta
\\ &\hspace{2.5cm}-\gamma_3\big(1-P_1(0)\Delta\big)-\gamma_4(1-\tau)\big(1+Q_0^+(0)\Delta\big) \Big\}\Delta=\xi \Delta,
\end{align*}
once $(\gamma_3,\gamma_4) \in \Gamma^+(\Delta, \xi)$.  The required bound ~\eqref{Errest2} for the probability of falsely rejecting the hypothesis that $1$ is an excitatory neighbor of $0$, is obtained from the r.h.s.\@ of~\eqref{upperboundfree}, ~\eqref{lowerboundex} and the union bound, and \@ ~\eqref{counterA}, ~\eqref{counterC}, and ~\eqref{failure3}, that allow to bound the probability of failure. 
The fact that $\Gamma^+(\Delta, \xi)$ is non empty is due to the fact that the r.h.s. of \eqref{excite-def}
does not exceed the length of the $\Delta$-admissible interval, which in turn can be bounded from above in the following way
\begin{equation}\label{short2}
 \tau - (P_1(0)+(1-\tau) Q_0^++P_0+Q_1^+) \Delta<
2- \tau +((1-\tau)Q_0^+-P_1(0))\Delta,
\end{equation}
(recall $\tau <1$), the above  r.h.s. being the value obtained at the l.h.s.\@ of  \eqref{excite-def} for $\gamma_3=\gamma_4=1$. 
\end{proof}

\begin{proof}[Proof of Proposition \ref{exestexc}] For any fixed acceptable $\Delta$, define the following parameters
\begin{equation}\label{define1}
p_0=1-P_0\Delta \in (0,1), \quad p_1^+=1-P_1^+(0)\Delta \in (0,1),
\end{equation}
\begin{equation}\label{define2}
q_0^+=(1-\tau)(1+Q_0^+\Delta)>1-\tau,\quad q_1^+=1+Q_1^+\Delta>1.
\end{equation}
Next, assume that $\xi \in \mathbb R$ and $\gamma_h \in (0,1), h=1,2,3,4,$ are such that $(\gamma_1, \gamma_2) \in \Gamma^0(\Delta, \xi)$ and $(\gamma_3, \gamma_4) \in \Gamma^+(\Delta, \xi)$, that is 
\begin{equation}\label{better1}
q_1^+\gamma_1+p_0\gamma_2=\xi+p_0-q_1^+,\quad p_1^+\gamma_3+q_0^+\gamma_4=p_1^+-q_0^+-\xi,
\end{equation}
and moreover the rates in the exponential functions appearing at the r.h.s. of \eqref{Errest1} and \eqref{Errest2} coincide, namely
\begin{equation}\label{better2}
\gamma_1 \sqrt {q_1^+/3}=\gamma_2 \sqrt {p_0/2}=\gamma_3 \sqrt {p_1^+/2}=\gamma_4 \sqrt{q_0^+/[3(1-\tau)]}.
\end{equation}
Summing side by side the two equations in \eqref{better1} we obtain
\begin{equation}\label{thelast}
q_1^+\gamma_1+p_0\gamma_2+p_1^+\gamma_3+q_0^+\gamma_4=p_0+p_1^+-q_0^+-q_1^+.
\end{equation}
One can solve the above equation, together with the three equations in \eqref{better2}, uniquely in $\gamma_h, h=1,2,3,4$. The fact that $\Delta$ is acceptable is equivalent to the positivity of the r.h.s. in \eqref{thelast}, which implies the positivity of all the $\gamma_h$'s, that necessarily share the same sign. On the other hand it is easily seen that they do not exceed $1$. Indeed, first evaluate the l.h.s. of \eqref{thelast} for $\gamma_h=1$ and $\gamma_k=0, k \neq h$, for $h=1,2,3$, then check that it is larger than the r.h.s. of \eqref{thelast}: this results from the inequalities
$$
2q_1^++q_0^+> p_0+p_1^+, \quad q_0^++q_1^+>p_1^+, \quad q_0^++q_1^+>p_0,
$$
obvious from \eqref{define1} and \eqref{define2}. Moreover, in order to prove that $\gamma_4<1$ observe that from \eqref{better2} it is immediately obtained that
$\gamma_1=\gamma_4 \sqrt {q_0^+/[q_1^+(1-\tau)]}$, that inserted at the l.h.s. of \eqref{thelast}, with $\gamma_2=\gamma_3=0$ and $\gamma_4=1$, leads to a value for the r.h.s. that exceeds the one prescribed by \eqref{thelast}. Indeed
$$
q_0^++\sqrt {q_1^+q_0^+/(1-\tau)}> p_0+p_1^+-q_0^+-q_1^+ \Leftrightarrow 2q_0^++q_1^++\sqrt {q_1^+q_0^+/(1-\tau)}> p_0+p_1^+.
$$ 
The inequality at the r.h.s. is easily checked, since the l.h.s. exceeds $2$, whereas the l.h.s. is smaller than $2$.

It is easily obtained that the common value to all the terms in the equalities \eqref{better2} is
\begin{equation}\label{zeta}
\frac {p_0+p_1^+-q_0^+-q_1^+}{\sqrt{2p_0}+\sqrt {2p_1^+}+\sqrt{3(1-\tau)q_0^+}+\sqrt{3q_1^+}}=\zeta=\zeta_+(\Delta)
\end{equation}
as given by \eqref{width}, from which the r.h.s. of \eqref{Errest1} and of \eqref{Errest2} become 
\begin{equation}\label{ratenull}
2\exp\{-m_0(T, \Delta, 0)(1-c)\Delta \zeta_+^2(\Delta)\}
\end{equation}
and
\begin{equation}\label{rateexci}
2\exp\{-m_0(T, \Delta, 0)(1-c) \Delta \zeta_+^2(\Delta)\}+2\exp\left \{-m_0(T, \Delta, 0)c^2/2\right \},
\end{equation}
respectively. Since the function
$$
c \in (0,1) \mapsto c^2/[2(1-c)]\in (0,+\infty)
$$
is invertible, with the inverse given by
 $$
x \in (0,+\infty) \mapsto \sqrt {x^2+2x}-x=1-\tanh \big(\log(1+2/x)/4\big) \in(0,1),
$$ 
setting $x=\Delta \zeta_+^2(\Delta)$ and
$$
m_0(T, \Delta, 0)= s^2T\Delta\big(1-s\Delta/2\big)^2/3
$$
as in \eqref{wanted0},
we express the r.h.s. of \eqref{ratenull} and \eqref{rateexci} as in \eqref{only1} and \eqref{only2}.
As far as the threshold $\xi_+(\Delta)$ appearing in these two formulas is concerned, this is obtained by subtracting the latter from the former equation in \eqref{better1}, obtaining
$$
\frac{p_1^++q_1^+-p_0-q_0^+}{2}+\frac{q_1^+\gamma_1+p_0\gamma_2-p_1^+\gamma_3-q_0^+\gamma_4}{2}=\xi=\xi_+(\Delta)
$$
Taking into account that
$$
q_1^+\gamma_1=\zeta_+ \sqrt {3q_1^+}, \quad p_0\gamma_2=\zeta_+ \sqrt {2p_0}, \quad p_1^+ \gamma_3= \zeta_+ \sqrt{2p_1^+}, \quad q_0^+\gamma_4= \zeta_+ \sqrt{3(1-\tau)q_0^+}
$$
and the expression for $\zeta_+$ given in \eqref{zeta} one finally arrives at
\begin{equation}\label{onemore}
\xi_+(\Delta)=\frac{(q_1^+-p_0)(\sqrt{2p_1^+}+\sqrt{3(1-\tau)q_0^+})-(q_0^+-p_1^+)(\sqrt{3q_1^+}+\sqrt{2p_0})}{\sqrt{2p_0}+\sqrt {2p_1^+}+\sqrt{3(1-\tau)q_0^+}+\sqrt{3q_1^+}}.
\end{equation}
To turn the formulas \eqref{onemore} and \eqref{zeta} into \eqref{sigmaplus} and \eqref{width} recall the definitions of $\Lambda$ and $\Xi$ in \eqref{A-B-Lambda}, and observe that $u^+(\Delta)=p_1-q_0$ and $l^+(\Delta)=q_1-p_0$.

\end{proof}

\begin{proof}[Proof of Proposition \ref{inhibit-new}]
First observe that, by the definition \eqref{intest} of $In_T(\Delta,r)$, with $m=(1-c)m_0(T,\Delta,r)$, when the null hypothesis holds
    \begin{equation}\label{crossing1in}
\mathbb P_{\mathbf{u}_0} \big(In_T(\Delta,r) < \xi\big)\leq
\mathbb P_{\mathbf u_0}\big(R^{D|C}_{m}(\Delta, r)-R^{B|A}_{m}(\Delta) \leq \xi \Delta^2\big),
    \end{equation}
    and, when the inhibitory hypothesis holds
    \begin{align}\notag 
\mathbb P_{\mathbf{u}_0} \big(In_T(\Delta,r)(\Delta) \geq \xi \big)
&\leq \mathbb P_{\mathbf{u}_0}\big(F_T(\Delta, r)\big)
\\&+\mathbb P_{\mathbf u_0}\big(R^{D|C}_{m}(\Delta, r)-R^{B|A}_{m}(\Delta) \geq \xi \Delta^2\big) \label{crossing2in}
\end{align}
Next, observe that if the null hypothesis holds, whenever
\begin{equation}\label{compl1}
R^{D|C}_{m}(\Delta,r)>\phi^1(0)\Delta \big(1-P_1(r)\Delta\big)(1-\sigma_1)
\end{equation}
and
\begin{equation}\label{compl2}
R^{B|A}_{m}(\Delta) <\phi^1(0) \Delta\big(1+Q_0^-(r)\Delta\big)(1+\sigma_2),
\end{equation}
 we obtain, for any choice of $\sigma_i \in (0,1)$, for $i=1,2$, taking into account that $\phi^1(0) \leq 1$,
\begin{align*}
&R^{D|C}_{m}(\Delta,r)-R^{B|A}_{m}(\Delta) >
\\& -\phi^1(0)\Delta\Big\{\big(Q_0^-(r)+P_1(r)\big)\Delta
+\sigma_2\big(1+Q_0^-(r)\Delta\big)+\sigma_1\big(1-P_1(r)\Delta\big) \Big\} \geq
\\
&-\Delta \left\{\big(Q_0^-(r)+P_1(r)\big)\Delta+\sigma_2\big(1+Q_0^-(r)\Delta\big)+\sigma_1\big(1-P_1(r)\Delta\big)\right\}=\xi \Delta^2,
\end{align*}
once $(\sigma_1,\sigma_2)\in \Sigma^0(r,\Delta,\xi)$. As a consequence the r.h.s. of \eqref{crossing1in} is bounded by the probability of the union of the complements of \eqref{compl1} and \eqref{compl2}, that can be bounded by their sum. Thus, exploiting \eqref{upperboundfree} and \eqref{lowerboundin}, the upper bound for the probability  \eqref{Errest3} that $0$ is a false inhibitory neighbor of $1$ is obtained. The fact that $\Sigma^0(\Delta,\xi)$ is non empty
is guaranteed since the maximum value achieved by the r.h.s.\@ in \eqref{thirdlineq} is clearly the length of the $(r, \Delta)$-admissible interval multiplied by $\Delta$
$$
\big[\tilde r\psi-  \big(Q_1^-(r)+Q_0^-(r)+P_1(r)+P_0\big)\big]\Delta+\tilde r \psi Q_1^-(r) \Delta^2
$$
\begin{equation}\label{radmi0}
=\big[\tilde r\psi-  \big(Q_0^-(r)+P_1(r)+P_0\big)\big]\Delta-(1-\tilde r \psi \Delta)Q_1^-(r) \Delta, 
\end{equation}
\begin{equation}\label{radmi}
< 1-\big(Q_0^-(r)+P_1(r)+P_0\big)\Delta,
\end{equation}
taking into account that $\tilde r \psi \Delta < (r+2) \psi \Delta \leq \psi T^-_{max} \leq 1-s <1$.
The quantity at the r.h.s. of \eqref{radmi}, in turn, is certainly smaller than $2+\big(Q_0^-(r)-P_1(r)\big)\Delta$,
the maximum achievable at the l.h.s.\@ in \eqref{thirdlineq}, for $\sigma_1=\sigma_2=1$.

Likewise, observe that if the inhibitory hypothesis holds, whenever 
\begin{equation}\label{compl3}
R^{D|C}_{m}(\Delta,r)<(\phi^1(0)-\tilde r \psi \Delta)\Delta(1+Q_1^-(r)\Delta)(1+\sigma_3)
\end{equation}
\begin{equation}\label{compl4}
R^{B|A}_{m}(\Delta) >\phi^1(0) \Delta \big(1-P_0\Delta \big)(1-\sigma_4),
\end{equation}
we obtain, taking into account once more that $\phi^1(0) \leq 1$
\begin{align*}
&R^{D|C}_{m}(\Delta,r)-R^{B|A}_{m}(\Delta)
< - \tilde r \psi \Delta^2 \big(1+Q_1^-(r)\Delta\big)(1+\sigma_3)
\\
&\hspace{1.5cm}+\phi^1(0)\Delta\Big\{\big(Q_1^-( r)+P_0\big)\Delta+\sigma_3\big(1+Q_1^-(r)\Delta\big)+\sigma_4\big(1-P_0 \Delta\big)\Big\}
\\
&\hspace{1cm}\leq\;\,\Delta\Big[(Q_1^-(r)+P_0-\tilde r \psi)\Delta-\tilde r \psi Q_1^-(r)\Delta^2\Big]
\\&\hspace{1.5cm}+\Delta\Big[\sigma_3\big(1+Q_1^-(r)\Delta\big)\big(1-\tilde r \psi \Delta\big)+\sigma_4\big(1-P_0 \Delta\big)\Big]=
\xi \Delta^2,
\end{align*}
once $(\sigma_3,\sigma_4) \in \Sigma^-(r, \Delta, \xi)$. As a consequence the display \eqref{crossing2in} is bounded by the probability of the union of the complements of \eqref{compl3} and \eqref{compl4}, that can be bounded by their sum. 
Thus, from \eqref{lowerboundfree}, \eqref{upperboundin} and \eqref{failure3},
one obtains the upper bound \eqref{Errest4} for the probability of missing to detect that $0$ is an inhibitory neighbor of $1$. The fact that $\Sigma^-(r, \Delta, \xi)$ is non empty is granted by the fact that the maximum value achievable by the r.h.s. of \eqref{fourthlineq} is again the length of the $(r, \Delta)$-admissible interval 
\begin{equation}\label{oncemore}
\big\{\tilde r\psi-
\big(Q_1^-(r)+Q_0^-(r)+P_1(r)+P_0\big)
+\tilde r \psi Q_1^-(r)\Delta \big\}\Delta<\big(\tilde r\psi-  P_0\big)\Delta 
\end{equation}
a bound obtained from the representation \eqref{radmi0} and the inequality $\tilde r \psi \Delta < 1$. Again using this inequality, the quantity at the r.h.s. is bounded by
$$
2-[\tilde r \psi-Q_1(r)+P_0]\Delta+(1-\tilde r \psi \Delta)Q_1^-(r) \Delta=\big(1+Q_1^-(r)\Delta\big)(1-\tilde r \psi \Delta)+1-P_0\Delta,
$$
which is the maximum value achievable by the l.h.s.\@ of \eqref{fourthlineq}, attained for $\sigma_3=\sigma_4=1$.
\end{proof}
\begin{proof}[Proof of Proposition \ref{exestinh}]
To perform this proof,  for any adequate $r$ and an $r$-acceptable time slot unit $\Delta$, in addition to $p_0=1-P_0\Delta$, already in use in the excitatory case, define for $r \geq 0$ the parameters
\begin{equation}\label{define3}
p_1^-=1-P_1(r)\Delta \in (0,1),
q_0^-=1+Q_0^-(r)\Delta>1, \,\, q_1^-=(1- \tilde r \psi \Delta)(1+Q_0^+(r)\Delta)>1- \tilde r \psi \Delta.
\end{equation}
Next, assume that $\xi \in \mathbb {R}$ and $\rho_h \in (0,1), h =1,2,3,4$, are such that $(\rho_1, \rho_2) \in \Sigma^0(r, \Delta, \xi)$ and $(\rho_3, \rho_4) \in \Sigma^-(r, \Delta, \xi)$, that is
\begin{equation}\label{better3}
p_1^-\rho_1+q_0^-\rho_2=p_1^--q_0^--\xi\Delta,\quad q_1^-\rho_3+p_0\rho_4=\xi \Delta +p_0-q_1^-,
\end{equation}
and moreover all the rates in the exponential rates appearing at the r.h.s. of the displays \eqref{Errest3} and \eqref{Errest4} coincide, namely
\begin{equation}\label{better4}
\rho_1\sqrt{p_1^-/2}=\rho_2\sqrt{q_0^-/3}=\rho_3\sqrt {q_1^-/[3(1-\tilde r \psi \Delta)]}=\rho_4\sqrt{p_0/2}
\end{equation}
Summing side by side the two equations in \eqref{better3}, we obtain
\begin{equation}\label{hereitis}
p_1^-\rho_1+q_0^-\rho_2+q_1^-\rho_3+p_0\rho_4=p_0+p_1^--q_0^--q_1^-.
\end{equation}
One can solve uniquely the above equation together with the three equations in \eqref{better4} determining $\rho_i$, $i=1,2,3,4$. The positivity of the r.h.s. above is equivalent to the $(r, \Delta)$-acceptability of $\Delta$, and this implies the positivity of the $\rho_h$'s. The fact that they do not exceed $1$ is obtained in the same way as in the excitatory case. Indeed, first evaluate the l.h.s. of \eqref{hereitis} for $\rho_h=1$ and $\rho_k=0, k \neq h$, for $h=1,2,4$, then check that it is larger than the r.h.s. of \eqref{hereitis}: this results from the inequalities
$$
q_1^-+q_0^-> p_0, \quad 2q_0^-+q_1^->p_0+p_1^-, \quad q_0^-+q_1^->p_1^-,
$$
obvious from \eqref{define3}. Moreover, in order to prove that $\rho_3<1$ observe that from \eqref{better4} it is immediately obtained that
$\rho_2=\rho_3=\sqrt {q_1^-/[q_0^0(1-\tilde r \psi \Delta)]}$, that inserted at the l.h.s. of \eqref{hereitis}, with $\rho_1=\rho_4=0$ and $\rho_3=1$, leads to a value for the r.h.s. that exceeds the one prescribed by \eqref{hereitis}. Indeed
$$
\sqrt {q_1^-q_0^-/(1-\tilde r \psi \Delta)}+q_1^-> p_0+p_1^+-q_0^+-q_1^+ \Leftrightarrow 2q_1^-+q_0^-+\sqrt {q_1^-q_0^-/(1-\tilde r \psi \Delta)}> p_0+p_1^+.
$$ 
The inequality at the r.h.s. is easily checked, since the l.h.s. exceeds $2$, whereas the l.h.s. is smaller than $2$.

As in the proof of Proposition \ref{exestexc}, the common value to all the terms in the equalities \eqref{better4} is easily proven to be
\begin{equation}\label{zforgotten}
\frac {p_0+p_1^--q_0^--q_1^-}{\sqrt {2p_0}+\sqrt{2p_1^-}+\sqrt {3q_0^-}+\sqrt{3(1-\tilde r\psi\Delta)q_1^-}}=\zeta_-=\zeta_-(\Delta, r)
\end{equation}
as given in \eqref{widthbis}, from which the r.h.s. of \eqref{Errest3} and of \eqref{Errest4} became respectively
$$
2\exp\{-m_0(T, \Delta, r)(1-c)\Delta^2 \zeta_-^2(\Delta, r)\}
$$
and
$$
2\exp\{-m_0(T, \Delta, r)(1-c)  \Delta^2 \zeta_-^2(\Delta, r)\}+2\exp\Big \{-m_0(T, \Delta, r)c^2/2\Big \}.
$$
Recalling that 
$$
m_0(T, \Delta, r)= s^2\Delta T\big(1-s\Delta/2\big)^2/(3+r)
$$
and setting $c^2=2(1-c)\Delta^2 \zeta_-^2(\Delta, r)$ we get 
$$
1-c=\tanh \big(\log(1+2/x)/4\big),\quad x=\Delta^2 \zeta_-^2(\Delta,r)
$$
leading to \eqref{rate-}, \eqref{only3} and \eqref{only4}. As far as the l.h.s. is concerned, by subtracting the latter from the former equation in \eqref{better1}, we obtain
$$
\frac {p_1^-+q_1^--p_0-q_0^-}{2\Delta}+\frac{q_1^-\rho_3+p_0\rho_4-p_1^-\rho_1-q_0^-\rho_2}{2\Delta}=\xi
$$
Taking into account that
$$
q_1^-\rho_3=\zeta_-\sqrt{3(1-\tilde r \psi \Delta)q_1^-}, \quad p_0\rho_4=\zeta_-\sqrt {2p_0}, \quad p_1^-\rho_1=\zeta_-\sqrt{2p_1^-}, \quad q_0^-\rho_2=\zeta_-\sqrt {3q_0^-}
$$
and the expression for $\zeta_-$ in \eqref{zforgotten}, we obtain
$$
\xi_-(\Delta)=
\frac {(q_1^--p_0)(\sqrt{2p_1^-}+\sqrt{3q_0^-})-(q_0^--p_1^-)(\sqrt{3(1-\tilde r \psi \Delta)q_1^-}+\sqrt{2p_0})}{\Delta(\sqrt{2p_0}+\sqrt{2p_1^-}+\sqrt{3q_0^-}+\sqrt{3(1-\tilde r \psi \Delta)q_1^-})},
$$
from which \eqref{sigmaminus} follows easily, once the quantities $\Lambda(r,\Delta)$ and $\Xi(r, \Delta)$ are introduced and the relations $\Delta u^-=p_1^--q_0^-$ and $\Delta l^-=q_1^--p_0$ are exploited.
\end{proof}

\end{document}